\documentclass[11pt,reqno]{amsart}

\usepackage[T1]{fontenc}
\usepackage{textcomp}
\usepackage{mathrsfs}
\usepackage{amsmath}
\usepackage{amsfonts}
\usepackage{amssymb}

\def\subjclass#1{{\renewcommand{\thefootnote}{}%
\footnote{\emph{Mathematics Subject Classification (2020):} #1}}}

\usepackage{amsfonts}
\usepackage{amssymb}

\hoffset=- 2cm \voffset=- 0cm 
 \theoremstyle{plain}
\newtheorem{Thm}{Theorem}

\newtheorem{Prop}[Thm]{Proposition}
\newtheorem{Rem}[Thm]{Remark}
\newtheorem{Lem}[Thm]{Lemma}
\newtheorem{Cor}[Thm]{Corollary}

\newtheorem{Def}[Thm]{Definition}

\usepackage{amssymb}
\usepackage{color}

\def\0{\mathbf 0}

\errorcontextlines=0 \numberwithin{equation}{section}
\numberwithin{Thm}{section}
\allowdisplaybreaks

\begin{document}

\title[Concentration phenomena for a logarithmic Schr\"{o}dinger-Poisson system]{Concentration phenomena for a logarithmic Schr\"{o}dinger-Poisson system with critical growth}

\author{Houzhi Tang}
\address{School of Mathematics and Statistics, Anqing Normal University, Anqing 246133, China}
\email{houzhitang@163.com}
\author{Ziqing Zhu$^*$}
\address{School of Mathematics and Statistics, Anqing Normal University, Anqing 246133, China}
\email{ziqingzhu1029@163.com}

\thanks{$^*$ Corresponding author}


\begin{abstract}
In this paper, we study the following logarithmic Schr\"{o}dinger-Poisson system with critical growth
$$
\begin{cases}
-\varepsilon^2 \Delta u + V(x)u -\phi u = \vartheta u\log u^2 + |u|^4 u, & x\in\mathbb{R}^3,\\
-\varepsilon^2 \Delta \phi = u^2, & x\in\mathbb{R}^3,
\end{cases}
$$
where $\varepsilon>0$ is a small parameter, $\vartheta\geq1$ is a real parameter, and the potential $V(x)$ is continuous satisfying some local conditions. By using variational methods, we prove the existence and concentration behavior of positive solutions of the above system for $\varepsilon$ small enough and $\vartheta$ large enough. Moreover, we establish a uniform Gaussian decay estimate for the positive solutions.

\end{abstract}
\maketitle

\section{Introduction and main results}
Over the past few decades, the nonlinear Schr\"{o}dinger-Poisson system of the form
\begin{equation}\label{In1}
\begin{cases}
-\Delta u + V(x)u + K(x) \phi u = f(u), & x\in\mathbb{R}^3,\\
-\Delta \phi = K(x)u^2, & x\in\mathbb{R}^3,
\end{cases}
\end{equation}
has been extensively investigated due to its physical relevance and rich mathematical structure.
Such a system appears when coupling a Schr\"{o}dinger field $\zeta=\zeta(t,x)$ with its electromagnetic field. In 1998, Benci and Fortunato \cite{bencifortunato1998} first introduced system \eqref{In1} on a bounded domain and proposed it as a model to describe the interaction of a charged particle with the electrostatic field. System \eqref{In1} or similar problems attracted many scholars' attention, and most of the literature focused on obtaining the existence and multiplicity of positive solutions, see \cite{{azzollinidaveniapomponio2010}, {azzollini2008ground}, {ceramivaira2010}, {peng2022existence}, {ruiz2006schrodinger}} and the references therein.

For the following stationary Schr\"{o}dinger-Poisson system
\begin{equation}\label{In2}
\begin{cases}
-\varepsilon^2 \Delta u + V(x)u + K(x)\phi u = f(x,u), & x \in \mathbb{R}^3,\\
-\varepsilon^2 \Delta \phi = K(x)u^2, & x \in \mathbb{R}^3,
\end{cases}
\end{equation}
considerable attention has been devoted to the existence of semiclassical solutions for this system and the concentration phenomena with respect to the parameter $\varepsilon$. In studying the existence of solutions of system \eqref{In2}, the following global conditions on $V(x)$ are often required which were introduced by Rabinowitz in \cite{rabinowitz1992}:\\
$(V) \ V\in C(\mathbb{R}^3,\mathbb{R})$ and $V_\infty=\lim\limits_{|x|\to\infty}V(x) > V_*=\inf\limits_{x\in\mathbb{R}^3}V(x)>0$.\\
The first multiplicity result for positive solutions of system \eqref{In2} was established by He \cite{he2011}, who employed the Ljusternik-Schnirelmann theory to prove the existence of positive solutions concentrating around the global minimum of $V(x)$.
For the following Schr\"{o}dinger-Poisson system with critical nonlinearity
\begin{equation}\label{In3}
\begin{cases}
-\varepsilon^2 \Delta u + V(x)u + \phi u = f(u) + u^{2^*-1}, & x \in \mathbb{R}^3,\\
-\varepsilon^2 \Delta \phi = u^2,\ u(x) > 0, & x \in \mathbb{R}^3,
\end{cases}
\end{equation}
He and Zou \cite{hezou2012} proved the existence of a positive solution when the potential $V(x)$ satisfies the global condition $(V)$. When the nonlinearity does not satisfy Ambrosetti-Rabinowitz condition, He and Li \cite{heli2015} obtained the positive solutions of system \eqref{In3} by using the Pohozaev-Pankov manifold method. Under the following local assumptions introduced by del Pino-Felmer \cite{delPino1996}:\\
$(V^1) \ V\in C(\mathbb{R}^N,\mathbb{R})$ and $\displaystyle\inf_{x\in\mathbb{R}^N} V(x)=V_*>0;$\\
$(V^2)$ There exists an open and bounded domain $\Lambda \subset \mathbb{R}^N$ satisfying
$$
V_*=\inf_{x\in\Lambda} V(x) < \min_{x\in\partial\Lambda} V(x).
$$
He and Zou \cite{hezou2018} showed the existence of multiple solutions of system \eqref{In3} using the penalization scheme developed in \cite{delPino1996} and Nehari manifold method \cite{szulkinweth2010}. For more related results, we refer to \cite{{feng2020}, {lihe2020}, {T2024}, {tangzhu2026existence}, {tang2027multiplicity}, {yang2016}, {zhaoliuzhao2013}} and the references therein.

In recent years, the following time-dependent logarithmic Schr\"{o}dinger equation given by
\begin{equation}\label{In4}
i\varepsilon \frac{\partial \Phi}{\partial t}
= -\varepsilon^2 \Delta \Phi + W(x)\Phi - \Phi \log|\Phi|^2, \ N\geq 3,
\end{equation}
where $\Phi:[0,+\infty)\times\mathbb{R}^N\to \mathbb{C}$, has also attracted much attention 	owing to its physical applications, such as quantum mechanics, quantum optics, nuclear physics, effective quantum and Bose-Einstein condensation (see \cite{zloshchastiev2010}). Standing wave solutions for system \eqref{In4} take the form $\Phi(t,x)=u(x)e^{-i\omega t/\varepsilon}$ with $\omega\in\mathbb{R}$, which leads to the problem
\begin{equation}\label{In5}
-\varepsilon^2 \Delta u + V(x)u = u\log u^2,\quad x \in\mathbb{R}^N,
\end{equation}
where $V(x)=W(x)-\omega$. From a mathematical point of view, problem \eqref{In5} is very interesting because many difficulties arise when using the variational method to find solutions. Alves and de Morais Filho \cite{alves2018existence} considered semiclassical state solutions for the logarithmic elliptic problem \eqref{In5} when $V(x)$ satisfies some suitable global conditions and obtained the existence of solutions of problem \eqref{In5} as well as the concentration behavior of solutions as $\varepsilon\to 0$. Later, Alves and Ji \cite{alvesji2020} continued to study the problem \eqref{In5}. They used the penalization method in order to prove the existence of positive solutions of problem \eqref{In5} as well as the concentration behavior under some suitable local conditions on $V(x)$. Other relevant results can be found in \cite{{alvesambrosio2024}, {alvesji20201}, {alvesji2022}, {daveniamontefuscosquassina2014}, {ji2016logarithmic}, {tanakazhang2017}} and the references therein.

Recently, Schr\"{o}dinger-Poisson systems involving logarithmic nonlinearities have also attracted considerable attention (see \cite{{cuimao2024}, {guoliliang2024}, {squassinaszulkin2015}, {wangzengzhou2025}}). In this direction, Peng \cite{peng2022existence} investigated the existence and concentration behavior of positive solutions for the following system
\begin{equation}\label{In6}
\begin{cases}
-\varepsilon^2 \Delta u + V(x)u - \phi u = u\log u^2, & x \in \mathbb{R}^3,\\
-\varepsilon^2 \Delta \phi = u^2, & x \in \mathbb{R}^3.
\end{cases}
\end{equation}
The author established the existence of positive solutions and investigated their concentration behavior as $\varepsilon\to0^+$, under suitable local assumptions on $V(x)$. After that, Peng and Jia \cite{pengjia2023} extended the system \eqref{In6} to the setting of a steep potential well, investigating the existence and concentration behavior of positive solutions. Li et al. \cite{litaowinkert2026} extended the study of system \eqref{In6} to the fractional setting and established analogous existence and concentration results under suitable local assumptions on $V(x)$. For the critical case, Cai and Zhao \cite{caizhao2025} obtained the existence of a ground state solution for a logarithmic Schr\"{o}dinger-Poisson system involving the nonlinearity $|u|^{p-2}u\log u^2$, where $4<p<6$. However, the concentration behavior and decay properties of solutions were not considered
in \cite{caizhao2025}. 
It is natural to investigate these properties for the logarithmic nonlinearity under local assumptions on $V(x)$.

Motivated by the above studies on Schr\"{o}dinger-Poisson systems, especially \cite{{caizhao2025}, {hezou2012},{peng2022existence},{ZZ2020}}, we study the existence and concentration behavior of positive solutions for the critical Schr\"{o}dinger-Poisson system involving logarithmic nonlinearity
\begin{equation}\label{1.1}
\begin{cases}
-\varepsilon^2 \Delta u + V(x)u-\phi u = \vartheta u\log u^2 + |u|^4 u, & x\in\mathbb{R}^3,\\
-\varepsilon^2 \Delta \phi = u^2, & x\in\mathbb{R}^3,
\end{cases}
\end{equation}
where $\varepsilon>0$ is a small parameter, $\vartheta\geq 1$ is a real parameter, and the potential function $V(x)\in C(\mathbb{R}^3,\mathbb{R})$. 
%
Throughout this paper, we make the following assumptions on $V(x)$:\\
$(V_1) \ V \in C(\mathbb{R}^3,\mathbb{R})$ and $\inf\limits_{x\in\mathbb{R}^3} V(x) = V_0> 0$;\\
$(V_2)$ there exists an open bounded set $\Omega \subset \mathbb R^3$ such that
$$
0< V_0 = \inf_{x\in\Omega} V(x) < \min_{\partial\Omega} V(x)
\quad\text{ and }\quad
\mathcal{M} = \{x\in\Omega : V(x) = V_0\} \neq \emptyset.
$$

The main result is stated as follows.

\begin{Thm}\label{T1.1}
Assume that $(V_1)$ and $(V_2)$ hold. Then there exists $\vartheta_* \geq 1$ such that, for every $\vartheta > \vartheta_*$, there exists $\varepsilon_* = \varepsilon_*(\vartheta) > 0$ such that, for each $\varepsilon \in \left(0,\varepsilon_*\right)$, system $\eqref{1.1}$ admits a positive solution $(u_\varepsilon,\phi_\varepsilon)\in H^1(\mathbb{R}^3)\times D^{1,2}(\mathbb{R}^3)$. Moreover, if $y_\varepsilon$ is a global maximum point of $u_\varepsilon$, then
$$
\lim_{\varepsilon\to 0^+} V(y_\varepsilon) = V_0.
$$
Besides, there exist constants $C_1, C_2 > 0$, independent of $\varepsilon$, such that
$$
0 < u_\varepsilon(x) \leq C_1 \exp\left(-C_2 \frac{|x - y_\varepsilon|^2}{\varepsilon^2}\right), \quad x\in\mathbb{R}^3.
$$
\end{Thm}

Several difficulties arise in the study of the properties of system \eqref{1.1}.
\begin{itemize}
\item Due to the presence of the logarithmic term, the associated energy functional is not well defined as a $C^{1}$-functional on $H^{1}(\mathbb{R}^{3})$, so the standard critical point theory cannot be applied directly. To overcome this difficulty, following the approach in \cite{{ji2016logarithmic}, {squassinaszulkin2015}}, we decompose the logarithmic term into a lower semicontinuous convex functional and a $C^1$ functional (see \eqref{2.5}). 
\item Since $s\log s^2 + s \neq o(s)$ as $s\to 0$ and the nonlocal Poisson term is involved, the penalization argument developed by del Pino and Felmer \cite{delPino1996} cannot be applied directly. To overcome this difficulty, we introduce a modified penalization scheme by truncating the $C^1$ functional of the logarithmic nonlinearity together with the critical term outside the potential well, while leaving the Poisson term unchanged.
\item The critical term and the lack of compactness of the embedding of $H^1(\mathbb{R}^3)$ into the space $L^p(\mathbb{R}^3)$, $p\in [2,6)$, prevent us from using the variational methods in a standard way, and some estimates involving Palais-Smale sequences are crucially involved.
\item A key ingredient in our analysis is the introduction of the parameter $\vartheta$. By taking $\vartheta$ sufficiently large, we are able to lower the mountain pass level below the critical value $\frac13 S^{\frac{3}{2}}$ (see Lemma \ref{L3.4}). On the other hand, we obtain a suitable $L^\infty$ estimate for the Poisson potential (see Lemma \ref{L3.5}), which is crucial
for controlling the nonlocal term and establishing the compactness of Palais-Smale sequences. 
\end{itemize}

This paper is organized as follows. In Section 2, we introduce the variational framework and present some preliminary results. In Section 3, we study an auxiliary problem and establish the existence and concentration behavior of its positive solutions. Finally, in Section 4, we complete the proof of Theorem \ref{T1.1}.

\section{Preliminaries}
In this section, we outline a variational framework for system \eqref{1.1} and give some preliminary lemmas.
For any measurable set $A \subset \mathbb R^3$, we denote by $|u|_{L^q(A)}$ the $L^q(A)$-norm of a function $u:\mathbb{R}^3 \to \mathbb{R}$ and by $|u|_q$ its $L^q(\mathbb{R}^3)$-norm.
Let $D^{1,2}(\mathbb{R}^3)$ be the completion of $C_c^\infty(\mathbb{R}^3)$ with respect to the norm
$$
\|u\|_{D^{1,2}}=\left(\int_{\mathbb{R}^3} |\nabla u|^2 dx\right)^{\frac{1}{2}}.
$$
We also consider the Sobolev space
$$
H^1(\mathbb{R}^3)=\left\{u\in L^2(\mathbb{R}^3): |\nabla u|\in L^2(\mathbb{R}^3)\right\}
$$
endowed with the norm
$$
\|u\|=\left(\int_{\mathbb{R}^3}\big(|\nabla u|^2 + |u|^2\big)dx\right)^{\frac{1}{2}}.
$$
The space $H^1(\mathbb{R}^3)$ is continuously embedded into $L^p(\mathbb{R}^3)$ for all $p\in [2,6]$ and compactly embedded into $L^p_{\text{loc}}(\mathbb{R}^3)$ for all $p\in [1,6)$. 

In the sequel, we denote by $S$ the best constant of the Sobolev embedding $D^{1,2}(\mathbb{R}^3)$ into $L^6(\mathbb{R}^3)$, that is,
$$
S:=\inf_{u\in D^{1,2}(\mathbb{R}^3)\setminus\{0\}}
\frac{\displaystyle\int_{\mathbb{R}^3} |\nabla u|^2 dx}
{\left(\displaystyle\int_{\mathbb{R}^3} |u|^6 dx\right)^{\frac{1}{3}}}.
$$

\begin{Lem}\label{L2.1}
Let $\{u_n\}$ be a bounded sequence in $H^1(\mathbb{R}^3)$. If there exists $R>0$ such that
$$
\limsup_{n\to\infty}\sup_{y\in\mathbb{R}^3}\int_{B_R(y)} |u_n|^2 dx = 0,
$$
then $u_n\to 0$ in $L^r(\mathbb{R}^3)$ for all $r\in (2,6)$.
\end{Lem}
 
By the Sobolev embedding theorem, we have the continuous embedding
\begin{equation}\label{2.1}
H^1(\mathbb{R}^3) \hookrightarrow L^{\frac{12}{5}}(\mathbb{R}^3).
\end{equation}
For any fixed $u \in H^1(\mathbb{R}^3)$, we define the functional $L_u : D^{1,2}(\mathbb{R}^3) \to \mathbb{R}$ by
$$
L_u(v) = \int_{\mathbb{R}^3} u^2 v dx.
$$
It follows from H\"{o}lder's inequality and \eqref{2.1} that
$$
|L_u(v)|
\leq \left(\int_{\mathbb{R}^3} |u|^{\frac{12}{5}} dx\right)^{\frac{5}{6}}
\left(\int_{\mathbb{R}^3} |v|^6 dx\right)^{\frac{1}{6}} \leq C |u|_{\frac{12}{5}}^2 \|v\|_{D^{1,2}} \leq C \|u\|^2 \|v\|_{D^{1,2}},
$$
which implies that $L_u$ is continuous on $D^{1,2}(\mathbb{R}^3)$. Thus, by the Lax-Milgram theorem, there exists a unique $\phi_u \in D^{1,2}(\mathbb{R}^3)$ such that
$$
\int_{\mathbb{R}^3} \nabla\phi_u \cdot \nabla v dx
= \int_{\mathbb R^3} u^2 v dx
$$
for all $v \in D^{1,2}(\mathbb{R}^3)$. Hence, $\phi_u$ is the unique weak solution of the equation
$$
-\Delta \phi_u = u^2 \ \text{ in } \mathbb{R}^3,
$$
and it is given by the Newton potential
\begin{equation}\label{Newton}
\phi_u(x)
= \frac{1}{4\pi}\int_{\mathbb{R}^3} \frac{u^2(y)}{|x-y|}dy.
\end{equation}

In order to study the system \eqref{1.1}, we use the change of variable $x \to \varepsilon x$ and we will look for the solutions of the problem
\begin{equation}\label{2.2}
\begin{cases}
-\Delta u + V(\varepsilon x)u - \phi u = \vartheta u\log u^2 + |u|^4 u, & x\in \mathbb{R}^3,\\
-\Delta \phi = u^2, & x\in \mathbb{R}^3.
\end{cases} 
\end{equation}
Substituting $\phi = \phi_u$ into system \eqref{2.2}, we can rewrite \eqref{2.2} as a single equation
\begin{equation}\label{2.3}
-\Delta u + V(\varepsilon x)u - \phi_u u =\vartheta u\log u^2 + |u|^4 u, \quad x\in \mathbb{R}^3. 
\end{equation}

Next, we can state the following useful properties which can be found in \cite{{azzollini2008ground},{peng2022existence}}.

\begin{Lem}\label{L2.2}
For every $u \in H^1(\mathbb{R}^3)$, the following properties hold.\\
$(i)$ There exists a constant $C > 0$ such that
$$
\|\phi_u\|_{D^{1,2}} \leq C|u|_{\frac{12}{5}}^2 \leq C\|u\|^2
\quad \text{and} \quad
\int_{\mathbb{R}^3} \phi_u u^2 dx \leq C|u|_{\frac{12}{5}}^4.
$$
Moreover, the mapping
$u \mapsto \phi_u : H^1(\mathbb{R}^3) \to D^{1,2}(\mathbb{R}^3)$
is continuous and maps bounded sets into bounded sets$;$\\
$(ii)$ $\phi_u \geq 0$ in $\mathbb{R}^3;$\\
$(iii) $ if $y \in \mathbb{R}^3$ and $\bar u(x)=u(x+y)$, then
$$
\phi_{\bar u}(x)=\phi_u(x+y)
\quad \text{and} \quad
\int_{\mathbb{R}^3} \phi_{\bar u}\bar u^2 dx
=\int_{\mathbb{R}^3} \phi_u u^2 dx;
$$
$(iv)$ $\phi_{ru}=r^2\phi_u$ for all $r\in\mathbb{R};$\\
$(v)$ if $u_n\rightharpoonup u$ in $H^1(\mathbb{R}^3)$, then
$\phi_{u_n}\rightharpoonup \phi_u$ in $D^{1,2}(\mathbb{R}^3);$\\
$(vi)$ if $u_n \rightharpoonup u$ in $H^1(\mathbb{R}^3)$, then
$$
\int_{\mathbb{R}^3} \phi_{u_n} u_n^2 dx
= \int_{\mathbb{R}^3} \phi_{u_n-u}(u_n-u)^2 dx + \int_{\mathbb{R}^3} \phi_u u^2 dx + o_n(1);
$$
$(vii)$ if $u_n \to u$ in $H^1(\mathbb{R}^3)$, then
$\phi_{u_n} \to \phi_u$ in $D^{1,2}(\mathbb{R}^3)$
and
$$
\int_{\mathbb{R}^3} \phi_{u_n} u_n^2 dx \to \int_{\mathbb{R}^3} \phi_u u^2 dx.
$$
\end{Lem}

%

The energy functional  $I_\varepsilon : H_\varepsilon \to (-\infty, +\infty]$ associated with problem \eqref{2.3} is defined by
$$
I_\varepsilon(u)=\frac{1}{2}\|u\|_\varepsilon^2
-\frac{1}{4}\int_{\mathbb{R}^3}\phi_u u^2dx
-{\vartheta}\int_{\mathbb{R}^3}{P}(u)dx
-\frac{1}{6}\int_{\mathbb{R}^3}|u|^6dx,
$$
where
$$
{P}(u)=\int_{0}^{u} \tau\log \tau^{2}d\tau
=\frac{1}{2} u^{2}\log u^{2}-\frac{u^{2}}{2}
$$
and
$$
H_\varepsilon:=\left\{u\in H^1(\mathbb{R}^3): \int_{\mathbb{R}^3} V(\varepsilon x)u^2dx<+\infty\right\}
$$
is endowed with the norm
$$
\|u\|_\varepsilon:=\left(\int_{\mathbb{R}^3} \big(|\nabla u|^2 + V(\varepsilon x) u^2\big)dx\right)^{\frac{1}{2}}.
$$
In view of $(V_1)$, $H_\varepsilon$ is a Hilbert space with the inner product
$$
\langle u,v \rangle_\varepsilon=\int_{\mathbb{R}^3} \big(\nabla u\cdot\nabla v + V(\varepsilon x) uv\big)dx.
$$

\begin{Def}\label{D2.4}
A weak solution of problem \eqref{2.3} is a function $u \in H^1(\mathbb{R}^3)$ satisfying $u^2 \log u^2 \in L^1(\mathbb{R}^3)$ and
$$
\int_{\mathbb{R}^3}\nabla u \cdot \nabla v dx
+\int_{\mathbb{R}^3} V(\varepsilon x) u v dx
-\int_{\mathbb{R}^3}\phi_u u v dx
=\vartheta \int_{\mathbb{R}^3} u v \log u^2 dx
+\int_{\mathbb{R}^3}|u|^4 u v dx
$$
for all $v \in C_c^\infty(\mathbb{R}^3)$.
\end{Def}

In what follows, we will introduce the version of mountain pass theorem without (PS) condition developed in \cite{alves2018existence}. As mentioned above, the functional $I_\varepsilon$ may not be well defined in $H_\varepsilon$, since there may exist $u \in H_\varepsilon$ such that 
$\displaystyle\int_{\mathbb{R}^3} u^2 \log u^2 dx = -\infty.$ 
Inspired by \cite{{ji2016logarithmic}, {squassinaszulkin2015}}, we decompose $I_\varepsilon$ into the sum of a $C^1$ functional and a convex lower semicontinuous functional.
For $\delta>0$ sufficiently small, we define
$$
F_1(\xi)=
\begin{cases}
0, & \xi = 0,\\[4pt]
-\dfrac{1}{2}\xi^2\log\xi^2, & 0 < |\xi| < \delta,\\[4pt]
-\dfrac{1}{2}\xi^2(\log\delta^2 + 3) + 2\delta|\xi| - \dfrac{1}{2}\delta^2, & |\xi| \geq \delta
\end{cases}
$$
and
$$
F_2(\xi)=
\begin{cases}
0, & |\xi| < \delta,\\[4pt]
\dfrac{1}{2}\xi^2\log\dfrac{\xi^2}{\delta^2} + 2\delta|\xi| - \dfrac{3}{2}\xi^2 - \dfrac{1}{2}\delta^2, & |\xi| \geq \delta.
\end{cases}
$$
Then,
\begin{equation}\label{1216}
F_2(\xi)-F_1(\xi)=\frac{1}{2}\xi^2\log\xi^2, \quad \forall \ \xi\in\mathbb{R}
\end{equation}
and the functional $I_\varepsilon:H_\varepsilon\to(-\infty,+\infty]$ can be rewritten as
\begin{equation}\label{2.5}
I_\varepsilon(u)=\Phi_\varepsilon(u)+\Psi(u), \quad \forall \ u\in H_\varepsilon,
\end{equation}
where
$$
\Phi_\varepsilon(u):=\frac{1}{2}\|u\|_\varepsilon^2+\frac{\vartheta}{2}\int_{\mathbb{R}^3}u^2dx
-\frac{1}{4}\int_{\mathbb{R}^3}\phi_u u^2dx
-\vartheta \int_{\mathbb{R}^3} F_2(u)dx
-\frac{1}{6}\int_{\mathbb{R}^3}|u|^6dx
$$
and
$$
\Psi(u):=\vartheta\int_{\mathbb{R}^3} F_1(u)dx.
$$
By repeating the argument in \cite{ji2016logarithmic}, we can prove that $F_1$ and $F_2$ possess the following properties:
\begin{itemize}
\item $F_1, F_2 \in C^1(\mathbb{R},\mathbb{R})$;
\item If $\delta > 0$ is small enough, then $F_1$ is a nonnegative, convex, even function and $F_1'(s)s \geq 0$ for all $s \in \mathbb{R}$, and
\begin{equation}\label{2.6}
\frac{1}{2} F_1'(s)s \leq F_1(s) \leq F_1'(s)s;
\end{equation}
\item $F_2'(s) \geq 0$ for $s > 0$ and $F_2'(s) > 0$ for $s > \delta$, and for each $p \in (2,6)$, there exists $C > 0$ such that for any $s \in \mathbb{R}$,
\begin{equation}\label{2.7}
|F_2'(s)| \leq C|s|^{p-1};
\end{equation}
\item $\dfrac{F_2'(s)}{s}$ is nondecreasing for $s > 0$ and $\dfrac{F_2'(s)}{s}$ is strictly increasing for $s > \delta$. Moreover, $\displaystyle\lim_{s\to+\infty}\frac{F_2'(s)}{s} = +\infty$.
\end{itemize}
Hereafter, let $\delta$ be fixed in such a way that the above properties hold. Then one can conclude that $\Psi$ is nonnegative, convex and lower semicontinuous, and $\Phi_\varepsilon \in C^1(H_\varepsilon,\mathbb{R})$. Next we will recall some definitions and results about convex analysis which shall be useful later.

\begin{Def}\label{D2.5}
Let $E$ be a Banach space, $E^*$ be the dual space of $E$ and $\langle\cdot,\cdot\rangle$ be the duality pairing between $E^*$ and $E$. Let $J: E \to (-\infty, +\infty]$ be a functional of the form $J(u)=\Phi(u)+\Psi(u)$, where $\Phi\in C^1(E,\mathbb R)$ and $\Psi$ is convex and lower semicontinuous. Then\\
$(i)$ The subdifferential $\partial J(u)$ of the functional $J$ at a point $u\in E$ is the set
$$
\big\{w\in E^*:\langle\Phi'(u),v-u\rangle+\Psi(v)-\Psi(u)\geq \langle w,v-u\rangle, \ \forall \ v\in E\big\};
$$
$(ii)$ a critical point of $J$ is a point $u\in E$ such that $J(u)<+\infty$ and $0\in\partial J(u)$, that is,
$$
\langle\Phi'(u),v-u\rangle+\Psi(v)-\Psi(u)\geq 0,\ \forall \ v\in E;
$$
$(iii)$ a Palais-Smale sequence at level $d$ $\left((\mathrm{PS})_d \text{ sequence for short }\right)$ for $J$ is a sequence $\{u_n\}\subset E$ such that $J(u_n)\to d$ and there exists a numerical sequence $\tau_n\to 0^+$ with
$$
\langle\Phi'(u_n),v-u_n\rangle+\Psi(v)-\Psi(u_n)\ge -\tau_n\|v-u_n\|, \ \forall \ v\in E;
$$
$(iv)$ we say that $J$ satisfies the Palais-Smale condition at level $d$ if every $\mathrm{(PS)}_d$ sequence for $J$ possesses a strongly convergent subsequence in $E;$\\
$(v)$ the effective domain of $J$ is the set $\mathcal{D}(J)=\{u\in E: J(u)<+\infty\}$.
\end{Def}

In the sequel, for each $u\in\mathcal{D}(I_\varepsilon)$, we define the functional $I_\varepsilon'(u):H_{\varepsilon,c}\to\mathbb{R}$ by
$$
\langle I_\varepsilon'(u),z\rangle
=\langle\Phi_\varepsilon'(u),z\rangle
+\vartheta\int_{\mathbb{R}^3} F_1'(u)zdx,\quad \forall \ z\in H_{\varepsilon,c},
$$
where
$$
H_{\varepsilon,c}:=\{u\in H_\varepsilon: u \text{ has compact support}\}.
$$
Further, we set
$$
\|I_\varepsilon'(u)\|_*
:=\sup\big\{\,|\langle I_\varepsilon'(u),z\rangle|
: z\in H_{\varepsilon,c},\ \|z\|_\varepsilon\leq 1\,\big\}.
$$
If $\|I_\varepsilon'(u)\|_*<+\infty$, then $I_\varepsilon'(u)$ can be extended to a bounded operator in $H_\varepsilon$, and so, it can be regarded as an element of $H_\varepsilon^*$.

The following lemma establishes the relationship between the critical points of $I_\varepsilon$ and the weak solutions of problem \eqref{2.3}.

\begin{Lem}\label{L2.6}
Let $I_\varepsilon$ be the functional defined in $\eqref{2.5}$. Then the following assertions hold.\\
$(i)$ If $u\in\mathcal{D}(I_\varepsilon)$ is a critical point of $I_\varepsilon$, then
$$
\langle\Phi_\varepsilon'(u),v-u\rangle+\Psi(v)-\Psi(u)\geq 0, \quad \forall \ v\in H_\varepsilon,
$$
or equivalently,
$$
\begin{aligned}
&\langle u,v-u \rangle_\varepsilon+\vartheta \int_{\mathbb{R}^3} u(v-u)dx
-\int_{\mathbb{R}^3}\phi_u u(v-u)dx
+\vartheta \int_{\mathbb{R}^3}F_1(v)dx-\vartheta \int_{\mathbb{R}^3}F_1(u)dx\\
&\geq\vartheta \int_{\mathbb{R}^3}F_2'(u)(v-u)dx +\int_{\mathbb{R}^3}|u|^4 u(v-u)dx,  \quad \forall \ v\in H_\varepsilon.
\end{aligned}
$$
$(ii)$ For each $u\in \mathcal{D}(I_\varepsilon)$ such that $\|I_\varepsilon'(u)\|_*<+\infty$, we have
$\partial I_\varepsilon(u)\neq\emptyset$, that is, there exists $w\in H_\varepsilon^*$, which is denoted by $w=I_\varepsilon'(u)$, such that
$$
\langle\Phi_\varepsilon'(u),v-u\rangle +\vartheta \int_{\mathbb{R}^3}F_1(v)dx
-\vartheta \int_{\mathbb{R}^3}F_1(u)dx \geq \langle w,v-u\rangle, \quad \forall \ v\in H_\varepsilon.
$$
$(iii)$ If $u\in \mathcal{D}(I_\varepsilon)$ is a critical point of $I_\varepsilon$, then $u$ is a weak solution of problem $\eqref{2.3}$.\\
$(iv)$ If $\{u_n\}\subset H_\varepsilon$ is a Palais-Smale sequence for $I_\varepsilon$, then
$\|I_\varepsilon'(u_n)\|_* = o_n(1)$.
In particular,
$$
|\langle I_\varepsilon'(u_n),z\rangle| \leq o_n(1)\|z\|_\varepsilon, \quad \forall \ z\in H_\varepsilon.
$$
$(v)$ If $\Lambda \subset \mathbb{R}^3$ is a bounded domain with regular boundary, then the functional $$\Psi_\Lambda(u):=\vartheta \int_\Lambda F_1(u)dx$$ belongs to $C^1\big(H^1(\Lambda),\mathbb{R}\big)$.
\end{Lem}

\begin{proof}
The proof can repeat the similar arguments in \cite{{alves2018existence},{peng2022existence}}, here we omit it.
\end{proof}

\begin{Rem}\label{L2.7}
If $u\in \mathcal{D}(I_\varepsilon)$ and $\|I_\varepsilon'(u)\|_*<+\infty$, then $F_1'(u)u\in L^1(\mathbb{R}^3)$.
\end{Rem}

As a consequence of  Remark \ref{L2.7}, we have the following corollaries.

\begin{Cor}\label{C2.8}
For every $u\in \mathcal{D}(I_\varepsilon)\setminus\{0\}$ with $\|I_\varepsilon'(u)\|_*<+\infty$, we have
$$
\langle I_\varepsilon'(u),u\rangle
=\int_{\mathbb{R}^3} |\nabla u|^2dx
+\int_{\mathbb{R}^3} V(\varepsilon x) u^2dx
-\int_{\mathbb{R}^3} \phi_u u^2dx -\vartheta \int_{\mathbb{R}^3} u^2\log u^2dx
-\int_{\mathbb{R}^3} |u|^6dx
$$
and
$$
I_\varepsilon(u)-\frac{1}{2}\langle I_\varepsilon'(u),u\rangle =\frac{\vartheta}{2}\int_{\mathbb{R}^3} u^2dx
+\frac{1}{4}\int_{\mathbb{R}^3} \phi_u u^2dx
+\frac{1}{3}\int_{\mathbb{R}^3} |u|^6dx.
$$
\end{Cor}

\begin{Cor}\label{C2.9}
If $\{u_n\}\subset H_\varepsilon$ is a Palais-Smale sequence for $I_\varepsilon$, then
$\langle I_\varepsilon'(u_n),u_n\rangle = o_n(1)\|u_n\|_\varepsilon$.
Moreover, if $\{u_n\}$ is bounded, we have
$$
\begin{aligned}
I_\varepsilon(u_n)
&= I_\varepsilon(u_n)-\frac{1}{2}\langle I_\varepsilon'(u_n),u_n\rangle + o_n(1)\|u_n\|_\varepsilon \\
&= \frac{\vartheta}{2}\int_{\mathbb{R}^3} u_n^2dx
+\frac{1}{4}\int_{\mathbb{R}^3} \phi_{u_n} u_n^2dx
+\frac{1}{3}\int_{\mathbb{R}^3} |u_n|^6dx
+ o_n(1)\|u_n\|_\varepsilon.
\end{aligned}
$$
\end{Cor}

\begin{Cor}\label{C2.10}
If $u\in H_\varepsilon$ is a critical point of $I_\varepsilon$ and $v\in H_\varepsilon$ satisfies
$F_1'(u)v\in L^1(\mathbb{R}^3)$,
then
$$
\langle I_\varepsilon'(u),v\rangle
=\langle \Phi_\varepsilon'(u),v\rangle
+\vartheta\int_{\mathbb{R}^3} F_1'(u)vdx
=0.
$$
\end{Cor}

Inspired by Szulkin \cite{szulkin1986minimax}, Alves and de Morais Filho \cite{alves2018existence} introduced a version of mountain pass theorem without (PS) condition for the functional of the type $I(u)=\Phi(u)+\Psi(u)$, where $\Phi\in C^1$ and $\Psi$ is convex and lower semicontinuous.

\begin{Prop}\label{P2.11}
Let $E$ be a Banach space and let $I:E\to(-\infty,+\infty]$ be a functional satisfying\\
$(i)$ $I=I_1+I_2$, where $I_1\in C^1(E,\mathbb R)$ and $I_2:E\to(-\infty,+\infty]$ is a convex, lower semicontinuous functional and $I_2\neq +\infty;$\\
$(ii)$ $I(0)=0$ and $I|_{\partial B_{r_0}(0)}\ge b_0$ for some $r_0,b_0>0;$\\
$(iii)$ $I(e)<0$ for some $e\notin \overline{B}_{r_0}(0)$.\\
Then for given $\tau>0$, there exists $u_\tau\in E$ such that
$$
\langle I_1'(u_\tau), w-u_\tau\rangle + I_2(w)-I_2(u_\tau) \geq -3\tau\|w-u_\tau\|, \quad \forall \ w\in E,
$$
and
$$
I(u_\tau)\in [c-\tau,\,c+\tau],
$$
where
$$
c:=\inf_{\gamma\in\Gamma}\sup_{t\in[0,1]} I(\gamma(t)),
$$
and
$$
\Gamma=\{\gamma\in C([0,1],E): \gamma(0)=0,\,I(\gamma(1))<0, \|\gamma(1)\|>r_0\}.
$$
\end{Prop}

\begin{Cor}\label{C2.12}
Under the conditions of Proposition $\ref{P2.11}$, there exists a $\mathrm{(PS)}_c$ sequence $\{u_n\}\subset E$ for $I$, that is, for any $w\in E$,
\begin{equation}\label{2.8}
I(u_n)\to c \quad \text{ and } \quad \langle I_1'(u_n), w-u_n\rangle + I_2(w)-I_2(u_n) \geq -\sigma_n\|w-u_n\|,
\end{equation}
with $\sigma_n\to 0^+$.
\end{Cor}

\section{An auxiliary problem}
In order to prove our main theorem, we will modify the problem \eqref{2.3} and then consider the existence of solutions to the auxiliary problem. For our problem, since the logarithmic nonlinearity fulfills $t\log t^2 + t \neq o(t)$ as $t\to 0$ and due to the occurrence of the nonlocal term $\phi_u$, we cannot directly apply the penalization argument employed in del Pino and Felmer \cite{delPino1996}. Here, we introduce a new scheme.

For $s\geq0$, we set
$$
\tilde F_2'(s)= \vartheta F_2'(s)+s^5.
$$
Choose $0<\ell<\displaystyle\frac{V_0+1}{4}$ and define
$$
\tilde F_*'(s)=
\begin{cases}
\tilde F_2'(s), & \text{ if } \tilde F_2'(s)\leq \ell s,\\
\ell s, & \text{ if } \tilde F_2'(s)>\ell s,
\end{cases}
$$
where $V_0$ is given in $(V_1)$. We set
$$
g_2(x,s)=\chi_\Omega(x)\tilde F_2'(s) + \big(1-\chi_\Omega(x)\big)\tilde F_*'(s),
$$
where $\chi_\Omega$ is the characteristic function of the set $\Omega$.

For $\varepsilon>0$, we define the auxiliary problem
\begin{equation}\label{3.1}
-\Delta u + \big(V(\varepsilon x)+\vartheta\big)u
=\phi_{u^+}u^+-\vartheta F_1'\big(u^+\big)+ g_2\big(\varepsilon x,u^+\big),
\end{equation}
where $u^+=\max\{u(x),0\}$.

\begin{Rem}\label{R3.1}
Note that if $u_\varepsilon$ is a positive solution of problem \eqref{3.1} satisfying $\tilde F_2'(u_\varepsilon(x))\leq \ell u_\varepsilon(x)$ for each $x\in \Omega_\varepsilon^c$, then it is also a positive solution of problem \eqref{2.3}, and consequently, $\left(u_\varepsilon\left(\frac{x}{\varepsilon}\right),\phi_{u_\varepsilon}\left(\frac{x}{\varepsilon}\right)\right)
\in H^1(\mathbb{R}^3)\times D^{1,2}(\mathbb{R}^3)$ is a positive solution of system \eqref{1.1}, where $\Omega_\varepsilon^c=\{x\in\mathbb{R}^3:\varepsilon x\notin \Omega\}$.
\end{Rem}

The energy functional $J_\varepsilon : H_\varepsilon \to (-\infty, +\infty]$ associated with
problem \eqref{3.1} is given by
$$
J_\varepsilon (u) =\frac{1}{2}\int_{\mathbb{R}^3} \big(|\nabla u|^2 + \big(V(\varepsilon x)+\vartheta\big)u^2\big) dx
-\frac{1}{4}\int_{\mathbb{R}^3} \phi_{u^+} |u^+|^2 dx
+\vartheta\int_{\mathbb{R}^3} F_1(u^+) dx
-\int_{\mathbb{R}^3} G_2(\varepsilon x, u^+) dx,
$$
where $G_2(\varepsilon x,u^+)=\displaystyle \int_{0}^{u^+} g_2(\varepsilon x,t)dt$.

The next lemma implies that $J_\varepsilon$ possesses the mountain pass geometry \cite{willem1996minimax}.

\begin{Lem}\label{L3.2}
Assume that $(V_1)$ and $(V_2)$ hold. Then the following properties hold.\\
$(i)$ there exist $\alpha,\rho>0$ such that $J_\varepsilon(u)\geq \rho$ with $\|u\|_\varepsilon=\alpha;$\\
$(ii)$ there exists $e\in H_\varepsilon$ such that $\|e\|_\varepsilon>\alpha$ and $J_\varepsilon(e)<0$.
\end{Lem}

\begin{proof}
$(i)$ By the definition of $G_2$, we have
$$
0 \leq G_2(x,s) \leq \vartheta F_2(s) + \frac{1}{6}s^6,\quad (x,s)\in \mathbb{R}^3\times [0,+\infty).
$$
Since $F_1\geq 0$, it follows from the Sobolev embedding theorem, Lemma \ref{L2.2}, and \eqref{2.7} that
$$
\begin{aligned}
J_\varepsilon(u) &\geq \frac{1}{2}\|u\|_\varepsilon^2
-\frac{1}{4}\int_{\mathbb{R}^3}\phi_{u}|u|^2dx
-\vartheta \int_{\mathbb{R}^3}F_2(u)dx
-\frac{1}{6}\int_{\mathbb{R}^3}|u|^6dx \\
&\geq \frac{1}{2}\|u\|_\varepsilon^2
-C_0\|u\|_\varepsilon^4
-C_1\|u\|_\varepsilon^p
-C_2\|u\|_\varepsilon^6.
\end{aligned}
$$
Since $p\in (2,6)$, the conclusion follows by choosing $\alpha>0$ sufficiently small.\\
$(ii)$ Fixing $0 \leq \varphi \in C_0^\infty(\Omega_\varepsilon)$ with $\varphi \not\equiv 0$, then we have
\begin{align*}
&J_\varepsilon(\tau\varphi)\\
&=\frac{\tau^2}{2}\|\varphi\|_\varepsilon^2
+\frac{\vartheta \tau^2}{2}\int_{\mathbb{R}^3}|\varphi|^2dx
-\frac{\tau^4}{4}\int_{\mathbb{R}^3}\phi_\varphi|\varphi|^2dx
-\frac{\vartheta\tau^2}{2}\int_{\mathbb{R}^3}\varphi^2\log|\tau\varphi|^2dx
-\frac{\tau^6}{6}\int_{\mathbb{R}^3}|\varphi|^6dx \\
&\leq \tau^2\left(
\frac{1}{2}\|\varphi\|_\varepsilon^2
+\frac{\vartheta}{2}\int_{\mathbb{R}^3}|\varphi|^2dx
-\frac{\vartheta}{2}\int_{\mathbb{R}^3}\varphi^2\log\varphi^2dx
-\vartheta\log(\tau)\int_{\mathbb{R}^3}\varphi^{2}dx
-\frac{\tau^4}{6}\int_{\mathbb{R}^3}|\varphi|^6dx
\right) \to -\infty
\end{align*}
as $\tau \to +\infty$. The proof of the lemma is now complete.
\end{proof}

By Proposition \ref{P2.11} and Corollary \ref{C2.12}, there exists a (PS) sequence $\{u_n\} \subset H_\varepsilon$ of $ J_\varepsilon$ at the level $c_\varepsilon>0$, where
$$
c_\varepsilon=\inf_{\gamma\in\Gamma_\varepsilon}\sup_{t\in[0,1]} J_\varepsilon(\gamma(t))
$$
and 
$$
\Gamma_\varepsilon:=\big\{\gamma\in C([0,1], H_\varepsilon): \gamma(0)=0, J_\varepsilon(\gamma(1))<0\big\}.
$$

\begin{Lem}\label{L3.3}
For any $\varepsilon>0$ and fixed $\vartheta\geq1$, all $\mathrm{(PS)}_c$ sequences of $J_\varepsilon$ are bounded in $H_\varepsilon$.
\end{Lem}

\begin{proof}
Let $\{u_n\} \subset H_\varepsilon$ be a $(PS)_c$ sequence of $J_\varepsilon$. By \eqref{2.6} and the monotonicity of $g_2(x,s)/s$ with respect to $s>0$, we have
$$
F_1(s)-\frac{1}{2} F_1'(s)s \geq 0 \quad \text{and} \quad \frac{1}{2} g_2(x,s)s - G_2(x,s) \geq 0.
$$
Together with \eqref{1216}, we deduce that
\begin{align}\label{3.2}
c + o_n(1) + o_n(1)\|u_n\|_\varepsilon
&= J_\varepsilon(u_n) - \frac{1}{2}\langle J_\varepsilon'(u_n), u_n\rangle \notag\\
&= \frac{1}{4}\int_{\mathbb{R}^3} \phi_{u_n^+} |u_n^+|^2 dx + \vartheta \int_{\mathbb{R}^3} \left(F_1(u_n^+) - \frac{1}{2}F_1'(u_n^+) u_n^+\right) dx \notag\\
&\quad+\int_{\mathbb{R}^3} \left(\frac{1}{2}g_2(\varepsilon x, u_n^+) u_n^+ - G_2(\varepsilon x, u_n^+)\right)dx \notag\\
&\geq\frac{1}{4}\int_{\mathbb{R}^3} \phi_{u_n^+} |u_n^+|^2 dx + \vartheta \int_{\Omega_\varepsilon} \left(F_1(u_n^+) - \frac{1}{2}F_1'(u_n^+) u_n^+\right) dx \notag\\
&\quad+ \int_{\Omega_\varepsilon} \left(\frac{1}{2}g_2(\varepsilon x, u_n^+) u_n^+ - G_2(\varepsilon x, u_n^+)\right)dx \notag\\
&= \frac{1}{4}\int_{\mathbb{R}^3} \phi_{u_n^+} |u_n^+|^2 dx + \frac{\vartheta}{2} \int_{\Omega_\varepsilon} |u_n^+|^2 dx + \frac{1}{3}\int_{\Omega_\varepsilon} |u_n^+|^6 dx.
\end{align}
Hence, we deduce that
\begin{equation}\label{1229}
\int_{\mathbb{R}^3}\phi_{u_n^+}|u_n^+|^2 dx \leq 4c + o_n(1) + o_n(1)\|u_n\|_\varepsilon,\quad
\vartheta \int_{\Omega_\varepsilon} |u_n^+|^2 dx
\leq 2c + o_n(1) + o_n(1)\|u_n\|_\varepsilon.
\end{equation}
and 
\begin{equation}\label{1231..}
\int_{\Omega_\varepsilon}|u_n^+|^6 dx \leq 3c + o_n(1) + o_n(1)\|u_n\|_\varepsilon.
\end{equation}
On the other hand, by \eqref{1216} and
$s^2\log s^2\leq s^6$ for $s\geq 0$, for $x\in \Omega_\varepsilon$ and $s\geq 0$, we have
$$
g_2(\varepsilon x,s)s-\vartheta F_1'(s)s
=\vartheta s^2\log s^2+\vartheta s^2+s^6 
\leq \vartheta s^2+(1+\vartheta)s^6.
$$
Moreover, for $x\in \Omega_\varepsilon^c$, we have
$$
g_2(\varepsilon x,s)s-\vartheta F_1'(s)s\leq \ell s^2.
$$
Thus, we obtain
\begin{align*}
&\|u_n\|_\varepsilon^2 + \vartheta \int_{\mathbb{R}^3} |u_n|^2 dx
\\
&= \int_{\mathbb{R}^3} \phi_{u_n^+} |u_n^+|^2 dx
- \vartheta \int_{\mathbb{R}^3} F_1'(u_n^+) u_n^+ dx
+ \int_{\mathbb{R}^3} g_2(\varepsilon x, u_n^+) u_n^+ dx
+ o_n(1)\|u_n\|_\varepsilon \\
&\leq \int_{\mathbb{R}^3} \phi_{u_n^+} |u_n^+|^2 dx
+ \vartheta \int_{\Omega_\varepsilon} |u_n^+|^2 dx
+ (\vartheta + 1) \int_{\Omega_\varepsilon} |u_n^+|^6 dx
+ \ell \int_{\Omega_\varepsilon^c} |u_n^+|^2 dx
+ o_n(1)\|u_n\|_\varepsilon.
\end{align*}
Since $V_0 + \vartheta \geq 4\ell$, we have
$$
\ell \int_{\Omega_\varepsilon^c} |u_n^+|^2 dx
\leq \frac{1}{4}\int_{\Omega_\varepsilon^c} \big(V(\varepsilon x)+\vartheta\big)|u_n|^2 dx \leq \frac{1}{4} \|u_n\|_\varepsilon^2
+ \frac{\vartheta}{4} \int_{\mathbb{R}^3} |u_n|^2 dx.
$$
Combining the above estimates with \eqref{3.2}-\eqref{1231..}, we have
$$
\frac{3}{4}\left(\|u_n\|_\varepsilon^2 + \vartheta \int_{\mathbb R^3} |u_n|^2 dx\right)
\leq (9 + 3\vartheta)c + o_n(1) + o_n(1)\|u_n\|_\varepsilon.
$$
Hence, $\{u_n\}$ is bounded in $H_\varepsilon$. Furthermore,
\begin{equation}\label{3.3}
\limsup_{n\to+\infty}\left(\|u_n\|_\varepsilon^2 + \vartheta \int_{\mathbb R^3}|u_n|^2 dx\right) \leq C(1+\vartheta)c,
\end{equation}
where $C>0$ is independent of $\varepsilon$ and $\vartheta$. This completes the proof.
\end{proof}

\begin{Lem}\label{L3.4}
Assume that $(V_1)$ and $(V_2)$ hold. Then there exist $\vartheta_*\geq1$ and $\varepsilon_*>0$ such that, for every $\vartheta>\vartheta_*$ and $\varepsilon\in(0,\varepsilon_*)$, there holds
$\displaystyle 0 < c_\varepsilon < \frac{1}{3}S^{\frac{3}{2}}$.
\end{Lem}

\begin{proof}
Choose $x_0\in\Omega$ and $R>0$ such that ${B_R(x_0)}\subset\Omega$. Let $0\le w\in C_0^\infty(B_R(0))$ with $w\not\equiv 0$ and set
$$
w_{\varepsilon,\vartheta}(x)=w\left(\sqrt{\vartheta}\left(x-\frac{x_0}{\varepsilon}\right)\right).
$$
Clearly, for any $\varepsilon\in(0,1)$ and $\vartheta\geq1$, we have
$$
\operatorname{supp} w_{\varepsilon,\vartheta}\subset B_{\frac{R}{\sqrt{\vartheta}}}\left(\frac{x_0}{\varepsilon}\right)\subset\Omega_\varepsilon.
$$
Since $V\in C(\mathbb{R}^3,\mathbb{R})$, there exists $M>0$ such that $V(x)\leq M$ for all $x\in {B_R(x_0)}$. By the definition of $J_\varepsilon$ and a change of variables, for any $t>0$, we obtain
\begin{align*}
&J_\varepsilon(t w_{\varepsilon,\vartheta})
= I_\varepsilon(t w_{\varepsilon,\vartheta}) \\
&\leq \frac{t^2}{2}\int_{\mathbb{R}^3} \big(|\nabla w_{\varepsilon,\vartheta}|^2 + (V(\varepsilon x)+\vartheta)|w_{\varepsilon,\vartheta}|^2\big) dx -\frac{\vartheta t^2}{2}\int_{\mathbb{R}^3} |w_{\varepsilon,\vartheta}|^2 \log\big(t^2|w_{\varepsilon,\vartheta}|^2\big) dx \\
&\leq \frac{1}{\sqrt{\vartheta}} \left(
\frac{t^2}{2}\int_{\mathbb{R}^3} \big(|\nabla w|^2 + (M+1)|w|^2\big)dy
-\frac{t^2}{2}\int_{\mathbb{R}^3} |w|^2\log|w|^2dy
-\frac{t^2\log t^2}{2}\int_{\mathbb{R}^3} |w|^2dy\right) \to -\infty
\end{align*}
as $t\to\infty$. Thus, $J_\varepsilon(t w_{\varepsilon,\vartheta}) < 0$ for $t>0$ sufficiently large. Set
$$
h(t):= A t^2 - B t^2 \log t^2,\quad t>0,
$$
where
$$
A := \frac{1}{2} \int_{\mathbb{R}^3} \big(|\nabla w|^2 + (M+1)|w|^2\big)dy
- \frac{1}{2} \int_{\mathbb{R}^3} |w|^2 \log |w|^2 dy
\quad \text{and} \quad 
B := \frac{1}{2}\int_{\mathbb{R}^3} |w|^2 dy>0.
$$
Since
$h'(t) = 2t\big(A - B - B\log t^2\big)$,
we deduce that $h'(t) > 0$ for $t\in (0,t_*)$ and $h'(t) < 0$ for $t\in (t_*,+\infty)$, where
$$
t_* = \exp\left(\frac{A}{2B}-\frac12\right).
$$
Hence, we obtain
$$
\max_{t>0} h(t) = h(t_*)=A t_*^2 - B t_*^2 \log t_*^2 
= B\exp\left(\frac{A}{B}-1\right):= C.
$$
Together with the definition of $c_\varepsilon$, we have
$$
0 < c_\varepsilon \leq \max_{t\ge 0} J_\varepsilon(t w_{\varepsilon,\vartheta})
\leq \frac{1}{\sqrt{\vartheta}} \max_{t>0} h(t)
= \frac{C}{\sqrt{\vartheta}},
$$
where $C>0$ is independent of $\varepsilon$ and $\vartheta$. Taking $\vartheta\geq1$ sufficiently large such that
$$
\frac{C}{\sqrt{\vartheta}} < \frac{1}{3} S^{\frac{3}{2}},
$$
we complete the proof.
\end{proof}

\begin{Lem}\label{L3.5}
For $\vartheta$ large enough, let $\{u_n\}\subset H_\varepsilon$ be a $\mathrm{(PS)}_c$ sequence of $J_\varepsilon$ with
$\displaystyle0 < c < \frac{1}{3}S^{\frac{3}{2}}$, then for each $\tau>0$, there exists $R=R(\tau, \varepsilon)>0$ such that
$$
\limsup_{n\to+\infty}\int_{\mathbb{R}^3\setminus B_R(0)}
\big(|\nabla u_n|^2 + (V(\varepsilon x)+\vartheta)|u_n|^2\big)dx \leq \tau. 
$$
\end{Lem}

\begin{proof}
By \eqref{Newton}, H\"{o}lder's inequality, Hardy's inequality, and Young's inequality, we have
\begin{align*}
\phi_{u_n^+}(x)
= \frac{1}{4\pi}\int_{\mathbb{R}^3} \frac{|u_n^+(y)|^2}{|x-y|}dy
&\leq \frac{1}{4\pi}\left(\int_{\mathbb{R}^3} |u_n^+(y)|^2dy\right)^{\frac{1}{2}}
\left(\int_{\mathbb{R}^3} \frac{|u_n^+(y)|^2}{|x-y|^2}dy\right)^{\frac{1}{2}} \\
&\leq \frac{1}{2\pi}\left(\int_{\mathbb{R}^3} |u_n|^2dy\right)^{\frac{1}{2}}
\left(\int_{\mathbb{R}^3} |\nabla u_n|^2dy\right)^{\frac{1}{2}} \\
&=\frac{1}{2\pi\sqrt{\vartheta}}
\left(\vartheta\int_{\mathbb{R}^3} |u_n|^2dy\right)^{\frac{1}{2}}
\left(\int_{\mathbb{R}^3} |\nabla u_n|^2dy\right)^{\frac{1}{2}}\\
&\leq \frac{1}{4\pi\sqrt{\vartheta}} \int_{\mathbb{R}^3} \big(|\nabla u_n|^2 + \vartheta|u_n|^2\big)dy \\
&\leq \frac{1}{4\pi\sqrt{\vartheta}} \left(\|u_n\|_\varepsilon^2+\vartheta\int_{\mathbb{R}^3} |u_n|^2 dx\right).
\end{align*}
Together with \eqref{3.3}, we obtain
$$
\limsup_{n\to+\infty}\big\|\phi_{u_n^+}\big\|_{L^\infty}
\leq \frac{C(1+\vartheta)c}{4\pi\sqrt{\vartheta}}
\leq C\sqrt{\vartheta},
$$
where $C>0$ is independent of $\varepsilon$ and $\vartheta$. Taking $\vartheta$ large enough such that $C\sqrt{\vartheta} <\displaystyle \frac{\vartheta}{4}$, there exists $n_0\in\mathbb{N}$ such that
\begin{equation}\label{3.4}
\big\|\phi_{u_n^+}\big\|_{L^\infty} \leq \frac{\vartheta}{4},\quad \forall  \ n\geq n_0. 
\end{equation}
Choose a cut-off function $\eta_R\in C^\infty(\mathbb{R}^3,[0,1])$ satisfying
$$
\eta_R(x)=
\begin{cases}
0, & x\in B_R(0),\\
1, & x\notin B_{2R}(0),
\end{cases}
$$
and $|\nabla\eta_R|\leq C/R$, where $C>0$ is independent of $R$.
Taking $\eta_R u_n$ as a testing function and using the fact that $J_\varepsilon'(u_n)u_n\eta_R \to 0$, we have
\begin{align*}
\int_{\mathbb{R}^3} \big(|\nabla u_n|^2 + (V(\varepsilon x) + \vartheta)|u_n|^2\big)\eta_R dx
&=\int_{\mathbb{R}^3} \phi_{u_n^+}|u_n^+|^2 \eta_R dx
-\vartheta \int_{\mathbb{R}^3} F_1'(u_n^+)u_n^+ \eta_R dx \\
&\quad+\int_{\mathbb{R}^3} g_2(\varepsilon x,u_n^+)u_n^+ \eta_R dx
-\int_{\mathbb{R}^3} u_n\nabla u_n\cdot \nabla\eta_R dx + o_n(1).
\end{align*}
Take $R>0$ large enough such that $\Omega_\varepsilon \subset B_R(0)$. Using the fact that $F_1'(s)s \geq 0$ for all $s\in\mathbb{R}$, \eqref{3.4}, the definition of $g_2$, H\"{o}lder's inequality, and the boundedness of $\{u_n\}$, we have
\begin{align*}
&\int_{\mathbb{R}^3} \big(|\nabla u_n|^2 + (V(\varepsilon x) + \vartheta)|u_n|^2\big)\eta_R dx \\
&\leq \frac{\vartheta}{4}\int_{\mathbb{R}^3} |u_n^+|^2 \eta_R dx
+\ell \int_{\Omega_\varepsilon^c} |u_n^+|^2 \eta_R dx +\frac{C}{R}\left(\int_{\mathbb{R}^3}|u_n|^2 dx\right)^{\frac{1}{2}}
\left(\int_{\mathbb{R}^3}|\nabla u_n|^2 dx\right)^{\frac{1}{2}} + o_n(1) \\
&\leq \left(\frac{\vartheta}{4}+\ell\right)\int_{\mathbb{R}^3} |u_n|^2 \eta_R dx
+\frac{C}{R}+o_n(1),
\end{align*}
By the choice of $\ell$, we have
$$
\frac{\vartheta}{4}+\ell \leq \frac{V_0+\vartheta}{2} \leq \frac{V(\varepsilon x)+\vartheta}{2}.
$$
Thus, we obtain
$$
\int_{\mathbb{R}^3} \big(|\nabla u_n|^2 + (V(\varepsilon x) + \vartheta)|u_n|^2\big)\eta_R dx
\leq\frac{C}{R} + o_n(1).
$$
Recalling that $\eta_R = 1$ in $\mathbb{R}^3 \setminus B_{2R}(0)$ and letting $R\to+\infty$, we conclude that
$$
\lim_{R\to+\infty}\limsup_{n\to+\infty} \int_{\mathbb{R}^3\setminus B_R(0)} \big(|\nabla u_n|^2 + (V(\varepsilon x) + \vartheta)|u_n|^2\big) dx = 0.
$$
The proof is complete.
\end{proof}

\begin{Lem}\label{L3.6}
For $\vartheta$ large enough, the functional $J_\varepsilon$ satisfies the $\mathrm{(PS)}_c$ condition with
$0<c<\displaystyle \frac{1}{3} S^{\frac{3}{2}}$.
Moreover, up to a subsequence, there hold
$$
F_1(u_n^+)\to F_1(u^+) \ \text{ in } L^1(\mathbb{R}^3)
\quad \text{and} \quad
F_1'(u_n^+)u_n^+\to F_1'(u^+)u^+ \ \text{ in } L^1(\mathbb{R}^3).
$$
\end{Lem}

\begin{proof}
Let $\{u_n\}\subset H_\varepsilon$ be a $\mathrm{(PS)}_c$ sequence of $J_\varepsilon$. By Lemma \ref{L3.3}, up to a subsequence, we may assume that
$u_n\rightharpoonup u$ in $H_\varepsilon$.
Using Lemma \ref{L3.5} and the Sobolev embedding theorem, we deduce that
$$
u_n\to u \ \text{ in } L^p(\mathbb{R}^3),\quad \forall \ p\in [2,6).
$$
Furthermore, by Lemma \ref{L2.2}, \eqref{2.7}, and the definition of $g_2$, we have
$$
\int_{\mathbb{R}^3} \phi_{u_n^+}|u_n^+|^2 dx \to \int_{\mathbb{R}^3} \phi_{u^+}|u^+|^2 dx,
\quad
\int_{\Omega_\varepsilon} F_2'(u_n^+)u_n^+ dx \to \int_{\Omega_\varepsilon} F_2'(u^+)u^+ dx,
$$
and
$$
\int_{\Omega_\varepsilon^c} \widetilde{F}_*'(u_n^+)u_n^+ dx \to \int_{\Omega_\varepsilon^c} \widetilde{F}_*'(u^+)u^+ dx.
$$
On the other hand, by the Brezis-Lieb lemma, we obtain
$$
\int_{\Omega_\varepsilon} |u_n^+|^6 dx = \int_{\Omega_\varepsilon} |u^+|^6 dx
+ \int_{\Omega_\varepsilon} |u_n^+ - u^+|^6 dx + o_n(1).
$$
Consequently, we deduce that
\begin{equation}\label{3.5}
\begin{aligned}
&\int_{\mathbb{R}^3} g_2(\varepsilon x, u_n^+) u_n^+ dx\\
&= \vartheta \int_{\Omega_\varepsilon} F_2'(u^+) u^+ dx
+ \int_{\Omega_\varepsilon} |u^+|^6 dx
+ \int_{\Omega_\varepsilon^c} \widetilde F_*'(u^+) u^+ dx
+ \int_{\Omega_\varepsilon} |u_n^+ - u^+|^6 dx + o_n(1) \\
&= \int_{\mathbb{R}^3} g_2(\varepsilon x, u^+) u^+ dx
+ \int_{\Omega_\varepsilon} |u_n^+ - u^+|^6 dx + o_n(1).
\end{aligned}
\end{equation}
Since $\{J_\varepsilon(u_n)\}$ and $\{u_n\}$ are bounded, by Fatou's lemma, we obtain
\begin{equation}\label{1217}
\int_{\mathbb{R}^3} F_1(u^+)dx
\leq \liminf_{n\to\infty}\int_{\mathbb{R}^3} F_1(u_n^+)dx
<+\infty.
\end{equation}
Thus, $u\in \mathcal{D}(J_\varepsilon)$. Using the standard argument, we have $\langle J_\varepsilon'(u),u\rangle=0$, that is,
$$
\|u\|_\varepsilon^2+\vartheta\int_{\mathbb{R}^3} |u|^2 dx
+\vartheta\int_{\mathbb{R}^3} F_1'(u^+)u^+dx
=\int_{\mathbb{R}^3} \phi_{u^+}|u^+|^2dx
+\int_{\mathbb{R}^3} g_2(\varepsilon x,u^+)u^+dx.
$$
Since $\langle J_\varepsilon'(u_n),u_n\rangle = o_n(1)$, we have
$$
\|u_n\|_\varepsilon^2+\vartheta\int_{\mathbb{R}^3} |u_n|^2 dx
+\vartheta\int_{\mathbb{R}^3} F_1'(u_n^+)u_n^+dx =\int_{\mathbb{R}^3} \phi_{u_n^+}|u_n^+|^2dx
+\int_{\mathbb{R}^3} g_2(\varepsilon x,u_n^+)u_n^+dx + o_n(1),
$$
together with \eqref{3.5} and $u_n \to u$ in $L^2(\mathbb{R}^3)$, we deduce that
\begin{equation}\label{3.6}
\|u_n - u\|_\varepsilon^2
+\vartheta\int_{\mathbb{R}^3} F_1'(u_n^+)u_n^+dx =\vartheta\int_{\mathbb{R}^3} F_1'(u^+)u^+dx
+\int_{\Omega_\varepsilon} |u_n^+-u^+|^6dx + o_n(1).
\end{equation}
By Fatou's lemma, it follows from \eqref{1217} and \eqref{3.6} that
\begin{align*}
\limsup_{n\to+\infty} \|u_n - u\|_\varepsilon^2
&\leq \vartheta \int_{\mathbb{R}^3} F_1'(u^+) u^+ dx
- \vartheta \liminf_{n\to+\infty} \int_{\mathbb{R}^3} F_1'(u_n^+) u_n^+ dx
+ \limsup_{n\to+\infty} \int_{\Omega_\varepsilon} |u_n^+ - u^+|^6 dx \\
&\leq \limsup_{n\to+\infty} \int_{\Omega_\varepsilon} |u_n^+ - u^+|^6 dx.
\end{align*}
Together with the fact that $|u_n^+ - u^+| \leq |u_n - u|$ and the Sobolev inequality, we obtain
\begin{equation}\label{3.7}
S\left(\limsup_{n\to+\infty}\int_{\Omega_\varepsilon} |u_n^+-u^+|^6 dx\right)^{\frac{1}{3}}
\leq \limsup_{n\to+\infty}\|u_n-u\|_\varepsilon^2 \\
\leq \limsup_{n\to+\infty}\int_{\Omega_\varepsilon} |u_n^+-u^+|^6 dx.
\end{equation}
If
$\displaystyle\limsup\limits_{n\to+\infty}\int_{\Omega_\varepsilon} |u_n^+-u^+|^6 dx>0$,
then by \eqref{3.2}, \eqref{3.7}, and the Brezis-Lieb lemma, we have
$$
c \geq \frac{1}{3}\limsup_{n\to+\infty}\int_{\Omega_\varepsilon} |u_n^+|^6 dx \geq \frac{1}{3}\limsup_{n\to+\infty}\int_{\Omega_\varepsilon} |u_n^+-u^+|^6 dx \geq \frac{1}{3} S^{\frac{3}{2}},
$$
which contradicts $c<\displaystyle\frac{1}{3} S^{\frac{3}{2}}$. Hence,
$\displaystyle\int_{\Omega_\varepsilon} |u_n^+-u^+|^6 dx \to 0$.
Thus, by \eqref{3.6} and \eqref{3.7}, we have
$$
u_n \to u \text{ in } H_\varepsilon \quad \text{ and } \quad F_1'(u_n^+)u_n^+ \to F_1'(u^+)u^+ \ \text{ in } L^1(\mathbb{R}^3).
$$
Applying \eqref{2.6} and the dominated convergence theorem, we obtain
$$
F_1(u_n^+) \to F_1(u^+) \ \text{ in } L^1(\mathbb{R}^3).
$$
Using the strong convergence of $\{u_n\}$ in $H_\varepsilon$ and the definition of $G_2$, we have
$$
\int_{\mathbb{R}^3} G_2(\varepsilon x,u_n^+) dx \to \int_{\mathbb{R}^3} G_2(\varepsilon x,u^+) dx.
$$
Consequently, $J'_\varepsilon(u)=0$ and
$J_\varepsilon(u)=\lim\limits_{n\to+\infty}J_\varepsilon(u_n)=c>0$.
The proof is complete.
\end{proof}

\begin{Rem}\label{R3.7}
It follows from Lemma $\ref{L3.4}$ and Lemma $\ref{L3.6}$ that $J_\varepsilon$ possesses a nontrivial critical point $u_\varepsilon \in H_\varepsilon$ satisfying $J_\varepsilon(u_\varepsilon)=c_\varepsilon>0$. Moreover, by the strong maximum principle \cite{vazquez1984}, we get $u_{\varepsilon}(x)>0$ a.e. for $x\in\mathbb{R}^3$.
\end{Rem}

In what follows, we set
$$
\mathcal{N}_\varepsilon=\big\{u\in \mathcal{D}(J_\varepsilon)\setminus\{0\}: \langle J_\varepsilon'(u),u\rangle=0\big\}.
$$

\begin{Lem}\label{L3.8}
For each $u\in \mathcal{D}(J_\varepsilon)$ with $u^+\not\equiv 0$, let $h_u:\mathbb{R}^+\to\mathbb{R}$ be defined as $h_u(t)=J_\varepsilon(tu)$.
Then there exists a unique $t_u>0$ such that
$$
h_u'(t)>0,\ t\in (0,t_u)
\quad
\text{ and }
\quad
h_u'(t)<0,\ t\in (t_u,+\infty).
$$
In particular,
$t_u u\in \mathcal{N}_\varepsilon$
and
$J_\varepsilon(t_u u)=\max\limits_{t\geq 0} J_\varepsilon(tu)$.
\end{Lem}

\begin{proof}
Since $\phi_{tu^+}=t^2\phi_{u^+}$, we have
$$
h_u(t)=
\frac{t^2}{2}\|u\|_\varepsilon^2+\frac{\vartheta t^2}{2}\int_{\mathbb{R}^3} |u|^2 dx
-\frac{t^4}{4}\int_{\mathbb{R}^3}\phi_{u^+}|u^+|^2dx
+\vartheta\int_{\mathbb{R}^3}F_1(tu^+)dx
-\int_{\mathbb{R}^3}G_2(\varepsilon x,tu^+)dx.
$$
Thus, we deduce that
$$
\frac{h_u'(t)}{t}
=\|u\|_\varepsilon^2+ \vartheta \int_{\mathbb{R}^3} |u|^2 dx-t^2\int_{\mathbb{R}^3}\phi_{u^+}|u^+|^2dx
+\vartheta\int_{\mathbb{R}^3}\frac{F_1'(tu^+)}{tu^+}|u^+|^2 dx
-\int_{\mathbb{R}^3}\frac{g_2(\varepsilon x,tu^+)}{tu^+}|u^+|^2 dx.
$$
Since $F_1'(s)/s$ is nonincreasing and $g_2(x,s)/s$ is nondecreasing for $s>0$, we deduce that $t\mapsto h_u'(t)/t$ is strictly decreasing on $(0,+\infty)$.
By the definitions of $F_1$ and $g_2$, there exists a unique $t_u>0$ such that $h_u'(t_u)=0$. Furthermore, $h_u'(t)>0$ for $t\in (0,t_u)$ and $h_u'(t)<0$ for $t\in (t_u,+\infty)$. Since
$$
\langle J_\varepsilon'(t_u u),t_u u\rangle = t_u h_u'(t_u)=0,
$$
we conclude that $t_u u\in \mathcal{N}_\varepsilon$ and
$J_\varepsilon(t_u u)=\max\limits_{t\geq 0}J_\varepsilon(tu)$.
The proof is complete.
\end{proof}
 
\begin{Rem}\label{R3.9}
The mountain pass level $c_\varepsilon$ possesses the following characterization $($see \cite{willem1996minimax}$):$
$$
c_\varepsilon=\inf_{\substack{u\in \mathcal{N}_\varepsilon}} J_\varepsilon(u).
$$
\end{Rem}

Now, we consider the limiting case of system \eqref{2.2}
\begin{equation}\label{3.9}
\begin{cases}
-\Delta u + V_0 u - \phi u = \vartheta u \log u^2 + |u|^4 u, & x\in\mathbb{R}^3,\\
-\Delta \phi = u^2, & x\in\mathbb{R}^3.
\end{cases}
\end{equation}
In the sequel, we shall show the existence of solutions of system \eqref{3.9}. The associated functional of system \eqref{3.9} is given by
\begin{equation}\label{3.10}
I_0(u) = \frac{1}{2}\|u\|_0^2 + \frac{\vartheta}{2}\int_{\mathbb{R}^3}|u|^2dx- \frac{1}{4}\int_{\mathbb{R}^3}\phi_{u}|u|^2dx - \frac{\vartheta}{2}\int_{\mathbb{R}^3} u^2 \log u^2 dx- \frac{1}{6}\int_{\mathbb{R}^3} |u|^6 dx,
\end{equation}
where 
$$
\|u\|_0^2 = \int_{\mathbb{R}^3} \big( |\nabla u|^2 + V_0 |u|^2 \big) dx.
$$
Let us define
$$
\mathcal{N}_0 = \big\{ u \in \mathcal{D}(I_0)\setminus\{0\} : \langle I_0'(u),u\rangle = 0 \big\}
$$
and
$$
c_0 = \inf_{u\in \mathcal N_0} I_0(u).
$$
It is easy to see that 
\begin{equation}\label{3.11}
I_0(u) =
\frac{\vartheta}{2}\int_{\mathbb{R}^3}|u|^2dx+ \frac{1}{4}\int_{\mathbb{R}^3}\phi_{u}|u|^2dx + \frac{1}{3}\int_{\mathbb{R}^3}|u|^6dx, \ \text{ on } \mathcal{N}_0.
\end{equation}

\begin{Lem}\label{1222}
For $\vartheta$ large enough, the limiting system $\eqref{3.9}$ admits a positive solution $u_0\in H^1(\mathbb{R}^3)$ satisfying $I_0(u_0)=c_0$.
\end{Lem}

\begin{proof}
Arguing as in Lemma \ref{L3.2}, $I_0$ satisfies the assumptions of Proposition \ref{P2.11}. By Corollary \ref{C2.12}, there exists a $\mathrm{(PS)}_c$ sequence $\{u_n\}\subset H^1(\mathbb{R}^3)$ for $I_0$. For each $u\in \mathcal{D}(I_0)\setminus\{0\}$, setting $g_u(t)=I_0(tu)$, by Lemma \ref{L2.2} and \eqref{3.10}, we have
$$
\frac{g_u'(t)}{t}
=\int_{\mathbb{R}^3}\big(|\nabla u|^2+V_0 u^2\big)dx
-t^2\int_{\mathbb{R}^3}\phi_u |u|^2dx
-\vartheta\int_{\mathbb{R}^3}u^2\log(t^2 u^2)dx
-t^4\int_{\mathbb{R}^3}|u|^6dx.
$$
It is easy to see that $t\mapsto g_u'(t)/t$ is strictly decreasing on $(0,+\infty)$ and
$$
\lim_{t\to 0^+}\frac{g_u'(t)}{t}=+\infty,\quad \lim_{t\to +\infty}\frac{g_u'(t)}{t}=-\infty.
$$
Therefore, there exists a unique $t_u>0$ such that $t_u u\in \mathcal{N}_0$ and $I_0(t_u u)=\max\limits_{t\geq 0}I_0(tu)$. Since $I_0(tu)\to -\infty$ as $t\to +\infty$, we deduce that
$$
0<c\leq \inf_{u\in \mathcal{D}(I_0)\setminus\{0\}}\max_{t\geq 0}I_0(tu)=c_0.
$$
Taking $w_{\varepsilon,\vartheta}$ as in the proof of Lemma \ref{L3.4} and recalling that $V(x)\geq V_0$, for $\vartheta$ sufficiently large, we obtain
$$
c_0\leq \max_{t\geq 0}I_0(t w_{\varepsilon,\vartheta})
\leq \max_{t\geq 0}J_\varepsilon(t w_{\varepsilon,\vartheta})
<\frac{1}{3} S^{\frac{3}{2}}.
$$
Using the similar argument as in Lemma \ref{L3.3}, $\{u_n\}$ is bounded in $H^1(\mathbb{R}^3)$. By Corollary \ref{C2.9}, we have
$$
c+o_n(1)
=\frac{\vartheta}{2}\int_{\mathbb{R}^3}|u_n|^2dx
+\frac{1}{4}\int_{\mathbb{R}^3}\phi_{u_n}|u_n|^2dx
+\frac{1}{3}\int_{\mathbb{R}^3}|u_n|^6dx.
$$
We claim that there exist $r,\beta>0$ and a sequence $\{x_n\}\subset\mathbb{R}^3$ such that, up to a subsequence,
$$
\int_{B_r(x_n)}|u_n|^2dx \geq \beta.
$$
Otherwise, by Lemma \ref{L2.1}, we have
$$
u_n\to 0 \ \text{ in } L^p(\mathbb{R}^3), \ p\in(2,6).
$$
It follows from Lemma \ref{L2.2} and \eqref{2.7} that
$$
\int_{\mathbb{R}^3}\phi_{u_n}|u_n|^2dx=o_n(1)
\quad\text{ and }\quad
\int_{\mathbb{R}^3}F_2'(u_n)u_ndx=o_n(1).
$$
Since $\langle I_0'(u_n), u_n\rangle = o_n(1)$, using above convergence results, we have
\begin{align*}
&\int_{\mathbb{R}^3} \big(|\nabla u_n|^2 + (V_0+\vartheta)|u_n|^2\big) dx\\
&= \int_{\mathbb{R}^3} \phi_{u_n}|u_n|^2 dx
- \vartheta \int_{\mathbb{R}^3} F_1'(u_n) u_n dx
+ \vartheta \int_{\mathbb{R}^3} F_2'(u_n) u_n dx
+ \int_{\mathbb{R}^3} |u_n|^6 dx + o_n(1) \\
&= -\vartheta \int_{\mathbb{R}^3} F_1'(u_n) u_n dx
+ \int_{\mathbb{R}^3} |u_n|^6 dx + o_n(1) \\
&\leq \int_{\mathbb{R}^3} |u_n|^6 dx + o_n(1),
\end{align*}
Together with the Sobolev inequality, we obtain
$$
S\left(\int_{\mathbb{R}^3} |u_n|^6 dx\right)^{\frac{1}{3}}\leq \int_{\mathbb{R}^3} |\nabla u_n|^2 dx \leq \int_{\mathbb{R}^3} \big(|\nabla u_n|^2 + (V_0+\vartheta)|u_n|^2\big) dx \leq \int_{\mathbb{R}^3} |u_n|^6 dx + o_n(1).
$$
Up to a subsequence, we may assume that
$$
\int_{\mathbb{R}^3}|u_n|^6 dx\to b\geq 0.
$$
If $b=0$, then $u_n\to 0$ in $H^1(\mathbb{R}^3)$. By Corollary \ref{C2.9}, we get $c=0$, which is a contradiction. Hence, $b>0$ and $S b^{\frac{1}{3}}\leq b$. Consequently, we have
$$
c\geq \lim_{n\to\infty}\frac{1}{3}\int_{\mathbb{R}^3}|u_n|^6 dx
=\frac{1}{3} b\geq \frac{1}{3}S^{\frac{3}{2}},
$$
which contradicts $\displaystyle c\leq c_0<\frac{1}{3}S^{\frac{3}{2}}$.
Set $\widetilde{u}_n(x)=u_n(x+x_n)$, for simplicity, we still denote $\widetilde{u}_n$ by $u_n$. Up to a subsequence, we may assume that there exists $u_0\in H^1(\mathbb{R}^3)$ such that
$$
\begin{cases}
u_n \rightharpoonup u_0 \neq 0 &\text{ in } H^1(\mathbb{R}^3),\\
u_n \to u_0 &\text{ in } L^p_{\mathrm{loc}}(\mathbb{R}^3),\ p\in[1,6),\\
u_n \to u_0 &\text{ a.e. in } \mathbb{R}^3.
\end{cases}
$$
Arguing as in \eqref{1217}, we obtain $u_0 \in \mathcal{D}(I_0)$. Moreover, by Lemma \ref{L2.2}, the Sobolev embedding theorem, and the boundedness of $\{{u}_n\}$ in $L^6(\mathbb{R}^3)$, for every $z \in C_0^\infty(\mathbb R^3)$, we have
$$
\int_{\mathbb{R}^3}\phi_{{u}_n}{u}_n zdx \to \int_{\mathbb{R}^3}\phi_{u_0}u_0 zdx,
\quad
\int_{\mathbb{R}^3}|{u}_n|^4 {u}_n zdx \to \int_{\mathbb{R}^3}|u_0|^4u_0 zdx.
$$
Together with Lemma \ref{L2.6} and \eqref{2.7}, this yields
$$
\langle I_0'(u_0), z\rangle
=\lim\limits_{n\to\infty}\langle I_0'({u}_n), z\rangle
=0.
$$
By Lemma \ref{L2.6} and Corollary \ref{C2.8}, we conclude that $u_0$ is a critical point of $I_0$ and $u_0 \in \mathcal{N}_0$. Therefore, by \eqref{3.11}, Lemma \ref{L2.2}, and Fatou's lemma, we have
\begin{align*}
c_0 \leq I_0(u_0) 
&= \frac{\vartheta}{2}\int_{\mathbb{R}^3}|u_0|^2 dx
+\frac{1}{4}\int_{\mathbb{R}^3}\phi_{u_0}|u_0|^2 dx
+\frac{1}{3}\int_{\mathbb{R}^3}|u_0|^6 dx \\
&\leq \liminf_{n\to\infty}\left(I_0({u}_n)-\frac{1}{2}\langle I_0'({u}_n),{u}_n\rangle\right) = c\leq c_0.
\end{align*}
Hence, $I_0(u_0) = c_0$. Since $I_0(t|u_0|) = I_0(tu_0)$ for all $t \ge 0$, we may replace $u_0$ by $|u_0|$, still denoted by $u_0$. Then $u_0$ is a nonnegative minimizer on $\mathcal{N}_0$. Since $u_0 \in \mathcal{N}_0$, the map $t \mapsto I_0(tu_0)$ attains its unique maximum at $t = 1$. It remains to prove that
$$
\langle I_0'(u_0), z \rangle = 0,\quad \forall \ z \in C_0^\infty(\mathbb{R}^3).
$$
Indeed, for any $z \in C_0^\infty(\mathbb R^3)$, the unique $t_s > 0$ such that $t_s(u_0 + sz) \in \mathcal{N}_0$ satisfies $t_s \to 1$ as $s \to 0$. Thus,
$$
0 \leq I_0(t_s(u_0 + sz)) - I_0(u_0) \leq I_0(t_s(u_0 + sz)) - I_0(t_s u_0) = s\langle I_0'(u_0), z\rangle + o(|s|),
$$
which implies that $\langle I_0'(u_0), z\rangle = 0$. Finally, as in Remark \ref{R3.7}, by the strong maximum principle \cite{vazquez1984}, we have $u_0 > 0$ a.e. in $\mathbb{R}^3$. The proof is complete. 
\end{proof}

The relation between $c_0$ and $c_\varepsilon$ is as follows.

\begin{Lem}\label{L3.10}
$\displaystyle \lim_{\varepsilon\to 0^+} c_\varepsilon = c_0$.
\end{Lem}

\begin{proof}
Since $\mathcal{M} \neq \emptyset$, without loss of generality, we may assume that $0 \in \mathcal{M}$. 
By the definition of $G_2$ and $(V_1)$, we get $J_\varepsilon(u) \geq J_\varepsilon(u^+) \geq I_\varepsilon(u^+) \geq I_0(u^+)$. Using Lemma \ref{L3.8} and Remark \ref{R3.9}, we have
\begin{equation}\label{3.12}
c_\varepsilon \geq c_0, \quad \forall \ \varepsilon > 0. 
\end{equation}
Let $u_0$ denote the positive solution of system \eqref{3.9} at the level $c_0$, that is, $I_0(u_0)=c_0$ and $u_0\in \mathcal{N}_0$. For our scope, define a cut-off function $\psi(x)\in C_0^\infty(\mathbb{R}^3,[0,1])$ by
$$
\psi(x)=
\begin{cases}
1, & x\in B_1(0),\\
0, & x\notin B_2(0)
\end{cases}
$$
and set $\psi_R(x)=\psi(x/R)$ and $u_R(x)=\psi_R(x)u_0(x)$. Then we have $0\leq u_R\leq u_0$ and
$$
u_R\to u_0 \ \text{ in } H^1(\mathbb{R}^3) \ \text{ as } R\to +\infty.
$$
For fixed $R>0$ and $\varepsilon>0$, Lemma \ref{L3.8} implies that there exists a unique $t_\varepsilon>0$ such that $t_\varepsilon u_R\in \mathcal{N}_\varepsilon$ and
$$
c_\varepsilon \leq J_\varepsilon(t_\varepsilon u_R)=\max_{t\geq 0} J_\varepsilon(t u_R).
$$
Noticing that $\operatorname{supp} u_R \subset \Omega_\varepsilon$ for $\varepsilon>0$ sufficiently small, it follows from $\langle J_\varepsilon'(t_\varepsilon u_R), t_\varepsilon u_R\rangle = 0$ that
\begin{align*}
&\int_{\mathbb{R}^3} \big(|\nabla u_R|^2 + V(\varepsilon x) u_R^2\big) dx\\
&=\vartheta \int_{\mathbb{R}^3} u_R^2 \log u_R^2 dx+\vartheta \log t_\varepsilon^2 \int_{\mathbb{R}^3} u_R^2 dx
+ t_\varepsilon^2 \int_{\mathbb{R}^3} \phi_{u_R} u_R^2 dx
+ t_\varepsilon^4 \int_{\mathbb{R}^3} |u_R|^6 dx,
\end{align*}
which implies that $\{t_\varepsilon\}$ is bounded for $\varepsilon>0$ sufficiently small. Moreover, we have
$$
J_\varepsilon(t_\varepsilon u_R)
= I_0(t_\varepsilon u_R)
+\frac{t_\varepsilon^2}{2}\int_{\mathbb{R}^3} \big(V(\varepsilon x)-V_0\big)u_R^2 dx \leq I_0(t_R u_R)
+\frac{t_\varepsilon^2}{2}\int_{\mathbb{R}^3} \big(V(\varepsilon x)-V_0\big)u_R^2 dx,
$$
where $t_R>0$ is such that $t_R u_R\in \mathcal{N}_0$ and
$$
I_0(t_R u_R)=\max_{t\geq 0} I_0(t u_R).
$$
Similarly, one can verify that $\{t_R\}$ is also bounded for $R$ large. Hence, up to a subsequence, we may assume that $t_R\to t_0\geq 0$ as $R\to\infty$. Moreover, there exists a constant $d \geq 1$ such that $t_R \leq d$ for all sufficiently large $R$.
Since
$$
\sup_{x\in B_{2R}(0)} |V(\varepsilon x)-V_0| \to 0 \ \text{ as } \varepsilon\to 0^+,
$$
which gives that
\begin{equation}\label{3.13}
\limsup_{\varepsilon\to 0^+} c_\varepsilon
\leq \limsup_{\varepsilon\to 0^+} J_\varepsilon(t_\varepsilon u_R)
\leq I_0(t_R u_R).
\end{equation}
Recalling that $F_1(s)$ is increasing for $s>0$, then $F_1(t_R u_R)\leq F_1(d u_0)$. Moreover, since $u_0\in \mathcal{N}_0$, we can infer that $F_1(d u_0)\in L^1(\mathbb{R}^3)$. Now, let $R\to +\infty$, by \eqref{2.6} and Lebesgue's dominated convergence theorem, we have
$$
F_1(t_R u_R)\to F_1(t_0 u_0) \ \text{ in } L^1(\mathbb{R}^3)
$$
and
$$
F_1'(t_R u_R) t_R u_R \to F_1'(t_0 u_0)t_0 u_0 \ \text{ in } L^1(\mathbb{R}^3).
$$
We claim that $t_0 = 1$. In fact, using the fact that $t_R u_R \to t_0 u_0$ in $H^1(\mathbb{R}^3)$, Lemma \ref{L2.2} and \eqref{2.7}, we obtain
$$
c_0 \leq \lim_{R\to+\infty} I_0(t_R u_R) = I_0(t_0 u_0) \leq \max_{t\ge 0} I_0(t u_0) = I_0(u_0) = c_0,
$$
which implies that $t_0 = 1$. Combining with \eqref{3.13}, we have
$$
\limsup_{\varepsilon\to 0^+} c_\varepsilon \leq I_0(u_0) = c_0.
$$
Together with \eqref{3.12}, we get $\lim\limits_{\varepsilon\to 0^+} c_\varepsilon = c_0$.
The proof is complete.
\end{proof}

\begin{Lem}\label{L3.11}
Let $\{w_n\}\subset \mathcal{N}_0$ be a sequence satisfying
$I_0(w_n)\to c_0$, $w_n\rightharpoonup w\not\equiv 0$ in $H^1(\mathbb{R}^3)$,
and
$\langle I_0'(w),w\rangle \leq 0$,
then
$w_n\to w$ in $H^1(\mathbb{R}^3)$.
\end{Lem}

\begin{proof}
Since $w\not\equiv 0$ and $\langle I_0'(w),w\rangle \leq 0$, there exists $t\in (0,1]$ such that $tw\in \mathcal{N}_0$. By \eqref{3.11} and Lemma \ref{L2.2}, we have
\begin{align*}
c_0 \leq I_0(tw)
&= \frac{\vartheta t^2}{2}\int_{\mathbb{R}^3}|w|^2 dx
+\frac{t^4}{4}\int_{\mathbb{R}^3}\phi_w|w|^2 dx
+\frac{t^6}{3}\int_{\mathbb{R}^3}|w|^6 dx \\
&\leq \frac{\vartheta}{2}\int_{\mathbb{R}^3}|w|^2 dx
+\frac{1}{4}\int_{\mathbb{R}^3}\phi_w|w|^2 dx
+\frac{1}{3}\int_{\mathbb{R}^3}|w|^6 dx \\
&\leq \liminf_{n\to\infty}\left(
\frac{\vartheta}{2}\int_{\mathbb{R}^3}|w_n|^2 dx
+\frac{1}{4}\int_{\mathbb{R}^3}\phi_{w_n}|w_n|^2 dx
+\frac{1}{3}\int_{\mathbb{R}^3}|w_n|^6 dx
\right) \\
&= \lim_{n\to\infty} I_0(w_n) = c_0,
\end{align*}
which implies that $t = 1$, $w\in \mathcal{N}_0$ and
$$
\int_{\mathbb{R}^3}|w_n|^2 dx \to \int_{\mathbb{R}^3}|w|^2 dx,
\quad
\int_{\mathbb{R}^3}\phi_{w_n}|w_n|^2 dx \to \int_{\mathbb{R}^3}\phi_{w}|w|^2 dx,
\quad
\int_{\mathbb{R}^3}|w_n|^6 dx \to \int_{\mathbb{R}^3}|w|^6 dx.
$$
Hence, $w_n \to w$ in $L^p(\mathbb{R}^3)$ for all $p\in [2,6]$. Since $w_n,w\in \mathcal{N}_0$, by \eqref{2.7} and Fatou's lemma, we deduce that
\begin{align*}
&\limsup_{n\to\infty}\left(\|w_n\|_0^2+\vartheta\int_{\mathbb{R}^3}|w_n|^2dx\right)\\
&\leq \int_{\mathbb{R}^3}\phi_w|w|^2 dx
+\int_{\mathbb{R}^3}|w|^6 dx
+\vartheta\int_{\mathbb{R}^3}F_2'(w)wdx
-\vartheta\int_{\mathbb{R}^3}F_1'(w)wdx\\
& =\|w\|_0^2+\vartheta\int_{\mathbb{R}^3}|w|^2dx.
\end{align*}
Since $w_n \to w$ in $L^2(\mathbb{R}^3)$, we obtain
$\limsup\limits_{n\to\infty} \|w_n\|_0^2 \leq \|w\|_0^2$.
Combining with the weak lower semicontinuity of the norm, we obtain $\|w_n\|_0\to\|w\|_0$, which implies that $w_n\to w$ in $H^1(\mathbb{R}^3)$. 
\end{proof}

\begin{Lem}\label{L3.12}
Let $\varepsilon_n \to 0^+$ and let $u_n \in H_{\varepsilon_n}$ be positive solutions of problem \eqref{3.1} satisfying
$J_{\varepsilon_n}(u_n) = c_{\varepsilon_n}$ and $J'_{\varepsilon_n}(u_n)=0$.
Then, up to a subsequence, there exists a sequence $\{x_n\} \subset \mathbb{R}^3$ such that
$\widetilde{u}_n(x) = u_n(x + x_n)$
possesses a strongly convergent subsequence in $H^1(\mathbb{R}^3)$.
Moreover, there exists $x_0 \in \Omega$ such that
$$
\lim_{n\to\infty}\varepsilon_n x_n = x_0 \ \text{ and } \ V(x_0)=V_0.
$$
\end{Lem}

\begin{proof}
By Lemma \ref{L3.10}, we have $c_{\varepsilon_n} \to c_0 > 0$ as $n \to \infty$. Arguing as in Lemma \ref{L3.3}, we obtain that $\{u_n\}$ is bounded in $H_{\varepsilon_n}$. Moreover, by the proofs of Lemma \ref{L3.4} and Lemma \ref{L3.5}, for $\vartheta$ sufficiently large, there holds
$$
\|\phi_{u_n}\|_{L^\infty} \leq \frac{\vartheta}{4}.
$$
\textbf{Step 1.} We claim that there exist $r,\beta>0$ and a sequence $\{x_n\}\subset\mathbb R^3$ such that
\begin{equation}\label{3.14}
\liminf_{n\to\infty}\int_{B_r(x_n)}|u_n|^2dx\geq \beta.
\end{equation}
Otherwise, up to a subsequence, we have
$$
\lim_{n\to\infty}\sup_{y\in\mathbb{R}^3}\int_{B_r(y)}|u_n|^2 dx = 0.
$$
From Lemma \ref{L2.1}, we have
$u_n\to 0$ in $L^p(\mathbb{R}^3)$ for $p\in(2,6)$.
By Lemma \ref{L2.2} and \eqref{2.7}, we get
$$
\int_{\mathbb{R}^3}\phi_{u_n}u_n^2dx = o_n(1)
\quad \text{ and } \quad
\int_{\mathbb{R}^3}F_2'(u_n)u_n dx = o_n(1).
$$
Since $\langle J_{\varepsilon_n}'(u_n),u_n\rangle = 0$, arguing as in the proof of Lemma \ref{1222}, together with the above estimates and $V_0+\vartheta > \ell$, we obtain
$$
\begin{aligned}
S\left(\int_{\Omega_{\varepsilon_n}} |u_n|^6 dx\right)^{\frac{1}{3}} 
\leq \int_{\mathbb{R}^3} |\nabla u_n|^2 dx 
&\leq \int_{\mathbb{R}^3} \big(|\nabla u_n|^2 + (V(\varepsilon_n x)+\vartheta)|u_n|^2\big) dx
- \ell \int_{\Omega_{\varepsilon_n}^c} |u_n|^2 dx \\
&\leq \int_{\Omega_{\varepsilon_n}} |u_n|^6 dx + o_n(1).
\end{aligned}
$$
On the other hand, by \eqref{3.2} and Lemma \ref{L3.10}, we have
$$
\limsup_{n\to\infty}\int_{\Omega_{\varepsilon_n}} |u_n|^6 dx \leq 3c_0 < S^{\frac{3}{2}}.
$$
Thus, $J_{\varepsilon_n}(u_n) \to 0$, which contradicts $c_0 > 0$. Hence, \eqref{3.14} holds.\\
\textbf{Step 2.} Set $\widetilde u_n(x) = u_n(x+x_n)$, then $\{\widetilde u_n\}$ is bounded in $H^1(\mathbb{R}^3)$. Up to a subsequence, there exists $\widetilde u\in H^1(\mathbb{R}^3)$ such that
$$
\begin{cases}
\widetilde u_n \rightharpoonup \widetilde u & \text{ in } H^1(\mathbb{R}^3),\\
\widetilde u_n \to \widetilde u & \text{ in } L^p_{\text{loc}}(\mathbb{R}^3),\ p\in [2,6),\\
\widetilde u_n \to \widetilde u & \text{ a.e. in } \mathbb{R}^3.
\end{cases}
$$
By \eqref{3.14}, we have
\begin{equation}\label{3.15}
\int_{B_r(0)} |\widetilde u|^2 dx \geq \beta, 
\end{equation}
which implies that $\widetilde u \not\equiv 0$.\\
\textbf{Step 3.} Now, we claim that $\operatorname{dist}(\varepsilon_n x_n,\Omega)\to 0$ as $n\to\infty$.
Arguing by contradiction, suppose that there exist $\varsigma>0$ and a subsequence, still denoted by itself, such that
$$
\operatorname{dist}(\varepsilon_n x_n,\overline{\Omega}) \geq \varsigma, \quad \forall \ n\in \mathbb{N}.
$$
Then there exists $r>0$ such that
$$
B_r(\varepsilon_n x_n)\subset \Omega^c, \quad \forall \ n\in \mathbb{N}.
$$
Choose a nonnegative sequence $\{w_j\}\subset C_0^\infty(\mathbb{R}^3)$ such that
$$
w_j \to \widetilde u \ \text{ in } H^1(\mathbb{R}^3).
$$
For fixed $j\in\mathbb{N}$ and $n$ sufficiently large, we have $\operatorname{supp} w_j \subset B_{r/\varepsilon_n}(0)$. Testing \eqref{3.1} with $w_j(x-x_n)$ and changing variables, we obtain
\begin{align*}
&\int_{\mathbb{R}^3}\nabla \widetilde u_n\cdot\nabla w_j dx
+\int_{\mathbb{R}^3}\big(V(\varepsilon_n x+\varepsilon_n x_n)+\vartheta\big)\widetilde u_n w_j dx \\
&=\int_{\mathbb{R}^3}\phi_{\widetilde u_n}\widetilde u_n w_j dx
-\vartheta\int_{\mathbb{R}^3}F_1'(\widetilde u_n)w_j dx
+\int_{\mathbb{R}^3}\widetilde F_*'(\widetilde u_n)w_j dx \\
&\leq \left(\frac{\vartheta}{4}+\ell\right)\int_{\mathbb{R}^3}\widetilde u_n w_j dx.
\end{align*}
Thus, we have
$$
\int_{\mathbb{R}^3}\nabla \widetilde u_n\cdot\nabla w_j dx
+\left(V_0+\frac{3\vartheta}{4}-\ell\right)\int_{\mathbb R^3}\widetilde u_n w_j dx \le 0.
$$
Letting $n\to\infty$ and then $j\to\infty$, we deduce that
$$
\int_{\mathbb{R}^3}|\nabla \widetilde u|^2 dx
+\left(V_0+\frac{3\vartheta}{4}-\ell\right)\int_{\mathbb{R}^3}|\widetilde u|^2 dx \leq 0,
$$
which contradicts \eqref{3.15}. Therefore, we conclude that $\operatorname{dist}(\varepsilon_n x_n,\Omega)\to 0$.\\
\textbf{Step 4.} From above step and the boundedness of $\Omega$, we can find $x_0\in \overline{\Omega}$ such that
$$
\varepsilon_n x_n \to x_0 \ \text{ as } n \to \infty.
$$
We will prove that $V(x_0)=V_0$ and $x_0\in \Omega$.
For each $n\in\mathbb{N}$, there exists $t_n>0$ such that $t_n\widetilde u_n\in \mathcal{N}_0$. By Lemma \ref{L3.8} and the definition of $J_{\varepsilon_n}$, we have
\begin{equation}\label{3.16}
c_0 \leq I_0(t_n\widetilde u_n) 
\leq I_0(t_n\widetilde u_n)+\frac{t_n^2}{2}\int_{\mathbb{R}^3}\big(V(\varepsilon_n x+\varepsilon_n x_n)-V_0\big)|\widetilde u_n|^2 dx \leq J_{\varepsilon_n}(t_n u_n) \leq J_{\varepsilon_n}(u_n)=c_{\varepsilon_n}.
\end{equation}
Since
$\langle I_0'(\widetilde u_n),\widetilde u_n\rangle \leq \langle J_{\varepsilon_n}'(u_n),u_n\rangle =0$,
we have $t_n\in (0,1]$.
We claim that $t_n\to 1$. Indeed, by the monotonicity of $F_1'(s)/s$ and $g_2(x,s)/s$, we obtain
$$
\frac{d}{dt}J_{\varepsilon_n}(t u_n)\geq t(1-t^2)\int_{\mathbb{R}^3}\phi_{u_n}u_n^2 dx,\quad t\in (0,1].
$$
Consequently, we have
\begin{equation}\label{1231.1}
J_{\varepsilon_n}(u_n)-J_{\varepsilon_n}(t_n u_n)
\geq \frac{(1-t_n^2)^2}{4}\int_{\mathbb{R}3}\phi_{u_n}u_n^2 dx.
\end{equation}
On the other hand, by \eqref{3.16} and Lemma \ref{L3.10}, we obtain
\begin{equation}\label{1231.2}
0\leq J_{\varepsilon_n}(u_n)-J_{\varepsilon_n}(t_n u_n)\leq c_{\varepsilon_n} -c_0 \to 0.
\end{equation}
Since $\widetilde u \neq 0$, it follows from Lemma \ref{L2.2} that
$$
\liminf_{n\to\infty}\int_{\mathbb{R}^3}\phi_{u_n}u_n^2 dx
=\liminf_{n\to\infty}\int_{\mathbb{R}^3}\phi_{\widetilde u_n}\widetilde u_n^2 dx \geq \int_{\mathbb{R}^3}\phi_{\widetilde u}\widetilde u^2 dx >0.
$$
Together with \eqref{1231.1} and \eqref{1231.2}, we obtain $t_n\to 1$. Using \eqref{3.16} and Fatou's lemma, we have
$$
0 = \lim_{n\to\infty}(c_{\varepsilon_n}-c_0) 
\geq \frac{1}{2}\liminf_{n\to\infty} t_n^2 \int_{\mathbb{R}^3}\big(V(\varepsilon_n x+\varepsilon_n x_n)-V_0\big)|\widetilde u_n|^2 dx \geq \frac{1}{2}\big(V(x_0)-V_0\big)\int_{\mathbb{R}^3}|\widetilde u|^2 dx.
$$
Since $\widetilde u\neq 0$ and $V(x_0)\geq V_0$, we conclude that $V(x_0)=V_0$. By $(V_2)$, we have $x_0\in \Omega$.\\
\textbf{Step 5.} In what follows, we will prove that
$\widetilde u_n \to \widetilde u \ \text{ in } H^1(\mathbb{R}^3)$.
Since $\varepsilon_n x_n \to x_0 \in \Omega$ as $n \to \infty$, for any $\psi \in C_0^\infty(\mathbb{R}^3)$ and $n$ sufficiently large, we have
\begin{align*}
&\int_{\mathbb{R}^3} \nabla \widetilde u_n \cdot \nabla \psi dx
+\int_{\mathbb{R}^3} \big(V(\varepsilon_n x + \varepsilon_n x_n) + \vartheta\big)\widetilde u_n \psi dx \\
&=\int_{\mathbb{R}^3} \phi_{\widetilde u_n} \widetilde u_n \psi dx
+ \vartheta \int_{\mathbb{R}^3} F_2'(\widetilde u_n)\psi dx
- \vartheta \int_{\mathbb{R}^3} F_1'(\widetilde u_n)\psi dx
+\int_{\mathbb{R}^3} |\widetilde u_n|^4 \widetilde u_n \psi dx.
\end{align*}
Letting $n \to \infty$, we obtain
\begin{align*}
&\int_{\mathbb{R}^3} \nabla \widetilde u \cdot \nabla \psi dx
+(V_0+\vartheta)\int_{\mathbb{R}^3} \widetilde u \psi dx \\
&=\int_{\mathbb{R}^3} \phi_{\widetilde u} \widetilde u \psi dx
+\vartheta \int_{\mathbb{R}^3} F_2'(\widetilde u)\psi dx
-\vartheta \int_{\mathbb{R}^3} F_1'(\widetilde u)\psi dx
+\int_{\mathbb{R}^3} |\widetilde u|^4 \widetilde u \psi dx.
\end{align*}
Taking $\psi = \eta_R \widetilde u$, where $\eta_R$ is a standard cut-off function, and letting $R \to +\infty$, we deduce that
$$
\|\widetilde u\|_0^2 +\vartheta \int_{\mathbb{R}^3}|\widetilde u|^2dx \leq \int_{\mathbb{R}^3} \phi_{\widetilde u} |\widetilde u|^2 dx
+\int_{\mathbb{R}^3} |\widetilde u|^6 dx +\vartheta \int_{\mathbb{R}^3} F_2'(\widetilde u)\widetilde u dx
-\vartheta \int_{\mathbb{R}^3} F_1'(\widetilde u)\widetilde u dx,
$$
which implies that
$\langle I_0'(\widetilde u), \widetilde u\rangle \leq 0$.
Set $w_n = t_n \widetilde u_n \in \mathcal{N}_0$. Since $t_n \to 1$, we have
$$
w_n \rightharpoonup \widetilde u \neq 0 \ \text{ in } H^1(\mathbb{R}^3).
$$
Moreover, by \eqref{3.16} and Lemma \ref{L3.10}, we obtain
$I_0(w_n) \to c_0$.
Then, by Lemma \ref{L3.11}, we have
$$
w_n \to \widetilde u \ \text{ in } H^1(\mathbb{R}^3),
$$
which is equivalent to
$$
\widetilde u_n \to \widetilde u \ \text{ in } H^1(\mathbb{R}^3).
$$
The proof is complete. 
\end{proof}

\begin{Lem}\label{L3.13}
Let $\{\widetilde u_n\}$ be the sequence obtained in Lemma $\ref{L3.12}$. Then there exists a constant $C>0$, independent of $n$, such that
$$
\|\widetilde u_n\|_{L^\infty} \leq C, \quad \forall \ n \in \mathbb{N}.
$$
Moreover, there holds
$$
\widetilde u_n(x) \to 0 \ \text{ as } \ |x|\to+\infty, \ \text{ uniformly in } n\in\mathbb{N}.
$$
\end{Lem}

\begin{proof}
By Lemma \ref{L3.12}, we have $\widetilde u_n \to \widetilde u$ in $H^1(\mathbb{R}^3)$. Moreover, $\|\phi_{\widetilde u_n}\|_{L^\infty} \leq \displaystyle \frac{\vartheta}{4}$.
For each $L>0$, let $u_{L,n} = \min\{\widetilde u_n, L\}$ and set
$$
\psi_{L,n} = \widetilde u_n u_{L,n}^{2(\beta-1)},\quad w_{L,n} = \widetilde u_n u_{L,n}^{\beta-1},
$$
where $\beta>1$ will be determined later.
Taking $\psi_{L,n}$ as a testing function in problem \eqref{3.1}, we obtain
$$
\int_{\mathbb{R}^3} \nabla \widetilde u_n \cdot \nabla \psi_{L,n}dx
\leq \int_{\mathbb{R}^3} \phi_{\widetilde u_n} \widetilde u_n \psi_{L,n}dx + \int_{\mathbb{R}^3} g_2(\varepsilon_n x + \varepsilon_n x_n,\widetilde u_n)\psi_{L,n}dx.
$$
By the definition of $g_2$ and \eqref{2.7}, for some $p\in (2,6)$, we have
$$
g_2(x,s) \leq \vartheta F_2'(s)+s^5 \leq C s^{p-1}+s^5 
\leq C(s+s^5), \quad s\geq 0.
$$
Thus, by the Sobolev inequality, we obtain
\begin{equation}\label{3.17}
\left(\int_{\mathbb{R}^3} |w_{L,n}|^6 dx\right)^{\frac{1}{3}}
\leq C \int_{\mathbb{R}^3} |\nabla w_{L,n}|^2 dx \\
\leq C\beta^2 \int_{\mathbb{R}^3} \big(1+|\widetilde u_n|^4\big)|w_{L,n}|^2 dx.
\end{equation}
On the other hand, since $\widetilde u_n \to \widetilde u$ in $L^6(\mathbb{R}^3)$, for any fixed $\beta>1$, there exists $K>0$ sufficiently large such that
$$
C\beta^2\left(\int_{\{\widetilde u_n>K\}} |\widetilde u_n|^6 dx\right)^{\frac{2}{3}} \leq \frac{1}{2},\quad \forall \ n\in \mathbb{N}.
$$
It follows from \eqref{3.17} and H\"{o}lder's inequality that
\begin{align*}
\left(\int_{\mathbb{R}^3} |w_{L,n}|^6 dx\right)^{\frac{1}{3}}
&\leq C\beta^2(1+K^4)\int_{\mathbb{R}^3} |w_{L,n}|^2 dx + C\beta^2\left(\int_{\{\widetilde u_n>K\}} |\widetilde u_n|^6 dx\right)^{\frac{2}{3}}
\left(\int_{\mathbb{R}^3} |w_{L,n}|^6 dx\right)^{\frac{1}{3}} \\
&\leq C\beta^2(1+K^4)\int_{\mathbb{R}^3} |w_{L,n}|^2 dx
+\frac{1}{2}\left(\int_{\mathbb{R}^3} |w_{L,n}|^6 dx\right)^{\frac{1}{3}},
\end{align*}
which implies that
$$
\left(\int_{\mathbb{R}^3} |w_{L,n}|^6 dx\right)^{\frac{1}{3}}
\leq C\beta^2(1+K^4)\int_{\mathbb{R}^3} |w_{L,n}|^2 dx.
$$
Taking $\beta=3$ and letting $L\to+\infty$, by Fatou's lemma, we have
$$
\left(\int_{\mathbb{R}^3} |\widetilde u_n|^{18} dx\right)^{\frac{1}{3}}
\leq C\int_{\mathbb{R}^3} |\widetilde u_n|^6 dx \leq C.
$$
Repeating the above arguments, we deduce that $\{\widetilde u_n\}$ is bounded in $L^q(\mathbb{R}^3)$ for all $q\in [2,+\infty)$.
Furthermore, we note that
$$
-\Delta \widetilde u_n
\leq -\Delta \widetilde u_n + \big(V(\varepsilon_n x+\varepsilon_n x_n)+\vartheta\big)\widetilde u_n \leq C\big(\widetilde u_n+\widetilde u_n^5\big).
$$
Clearly, $\{\widetilde u_n+\widetilde u_n^5\}$ is bounded in $L^2(\mathbb{R}^3)$. Moreover, we obtain
$$
\sup_{x\in B_1(y)} \widetilde u_n(x)
\leq C\left(
\left(\int_{B_2(y)} |\widetilde u_n|^2 dx\right)^{\frac{1}{2}}
+\left(\int_{B_2(y)} |\widetilde u_n+\widetilde u_n^5|^2 dx\right)^{\frac{1}{2}}
\right),
$$
which implies that $\{\widetilde u_n\}$ is bounded in $L^\infty(\mathbb{R}^3)$. Consequently,
$$
\sup_{x\in B_1(y)} \widetilde u_n(x)
\leq C\left(\int_{B_2(y)} |\widetilde u_n|^2 dx\right)^{\frac{1}{2}}.
$$
Since $\widetilde u_n \to \widetilde u$ in $L^2(\mathbb{R}^3)$, we have
$$
\lim_{R\to+\infty}\sup_{n\in\mathbb{N}}\int_{|x|\geq R} |\widetilde u_n|^2 dx = 0.
$$
Therefore, we obtain
$\widetilde u_n(x) \to 0$ as $|x|\to+\infty$ uniformly in $n\in\mathbb{N}$.
The proof is complete. 
\end{proof}

\section{Proof of Theorem \ref{T1.1}}
\begin{Lem}\label{L4.1}
Let $\varepsilon_n \to 0^+$ and let $u_n \in \mathcal{N}_{\varepsilon_n}$ be a positive solution of problem \eqref{3.1} satisfying $J_{\varepsilon_n}(u_n)\equiv c_{\varepsilon_n}$.
Then there exists $n^*\in\mathbb{N}$ such that
$$
\widetilde F_2'(u_n(x)) \leq \ell u_n(x), \quad \forall \ x\in \Omega_{\varepsilon_n}^c \text{ and } n\geq n^*.
$$
\end{Lem}

\begin{proof}
Suppose by contradiction that, up to a subsequence, there exists $z_n\in \Omega_{\varepsilon_n}^c$ such that
$$
\widetilde F_2'(u_n(z_n)) > \ell u_n(z_n),\quad \forall n\in\mathbb{N}.
$$
By Lemma \ref{L3.12}, there exists a sequence $\{x_n\}\subset\mathbb{R}^3$ such that $\widetilde u_n(x)=u_n(x+x_n)$ has a strongly convergent subsequence in $H^1(\mathbb{R}^3)$ and $\varepsilon_n x_n\to x_0\in\Omega$ as $n\to\infty$. Then there exist $r>0$ and $n_0\in\mathbb{N}$ such that $B_r(\varepsilon_n x_n)\subset\Omega$ for all $n\geq n_0$, which implies that
$$
B_{\frac{r}{\varepsilon_n}}(x_n)\subset\Omega_{\varepsilon_n} \ \text{ and } \ \Omega_{\varepsilon_n}^c\subset\mathbb{R}^3\setminus B_{\frac{r}{\varepsilon_n}}(x_n).
$$
Furthermore, by \eqref{2.7} and the definition of $\widetilde F_2'$, we have
$$
\lim_{s\to 0^+}\frac{\widetilde F_2'(s)}{s}
=\lim_{s\to 0^+}\left(\vartheta\frac{F_2'(s)}{s}+s^4\right)=0.
$$
Together with Lemma \ref{L3.13}, for $\ell > 0$ given in Section $3$, there exist $R>0$ and $n_1 \in \mathbb{N}$ such that
$$
\widetilde F_2'(\widetilde u_n(x)) \leq \ell \widetilde u_n(x),
\quad \forall \  |x| \geq R \text{ and } n \geq n_1.
$$
Recalling that $u_n(x) = \widetilde u_n(x - x_n)$, we obtain
$$
\widetilde F_2'(u_n(x)) \leq \ell u_n(x),
\quad \forall \  x \in \mathbb{R}^3 \setminus B_R(x_n) \text{ and } n \geq n_1.
$$
On the other hand, for given $R > 0$ above, there exists $n_2 \geq n_0$ such that
$$
\Omega_{\varepsilon_n}^c \subset \mathbb{R}^3 \setminus B_{\frac{r}{\varepsilon_n}}(x_n) \subset \mathbb{R}^3 \setminus B_R(x_n), \quad \forall \ n \geq n_2.
$$
Taking $n^* = \max\{n_1, n_2\}$, we conclude that
$$
\widetilde F_2'(u_n(x)) \leq \ell u_n(x),
\quad \forall \ x \in \Omega_{\varepsilon_n}^c \text{ and } n \geq n^*,
$$
which is a contradiction. The proof is complete.
\end{proof}

\noindent \textbf{Proof of Theorem \ref{T1.1}} 
Fix $\vartheta > \vartheta^*$ large enough. By Remark \ref{R3.7}, problem \eqref{3.1} has a positive solution $u_\varepsilon \in H_\varepsilon$ satisfying $J_\varepsilon(u_\varepsilon) = c_\varepsilon$ for $\varepsilon > 0$ small enough. Furthermore, Lemma \ref{L4.1} implies that there exists $\varepsilon^* = \varepsilon^*(\vartheta) > 0$ such that
$$
\widetilde F_2'(u_\varepsilon(x)) \leq \ell u_\varepsilon(x),\quad x \in \Omega_\varepsilon^c \text{ and } \varepsilon \in (0,\varepsilon^*).
$$
Thus, by Remark \ref{R3.1}, $u_\varepsilon$ is a positive solution of problem \eqref{2.3}. Letting
$$
w_\varepsilon(x) = u_\varepsilon\left(\frac{x}{\varepsilon}\right), \quad \varphi_\varepsilon(x) = \phi_{u_\varepsilon}\left(\frac{x}{\varepsilon}\right),
$$
thus, $(w_\varepsilon, \varphi_\varepsilon) \in H^1(\mathbb{R}^3) \times D^{1,2}(\mathbb{R}^3)$ is a positive solution of system \eqref{1.1} with $w_\varepsilon^2\log w_\varepsilon^2 \in L^1(\mathbb{R}^3)$.

Now we study the concentration behavior of the solutions. Let $\varepsilon_n \to 0^+$ and let $u_n = u_{\varepsilon_n}$. Set
$\widetilde u_n(x) = u_n(x + x_n)$, where $x_n$ is given in Lemma \ref{L3.12}. Firstly, we claim that there exists $\sigma > 0$ such that
\begin{equation}\label{4.1}
\|\widetilde u_n\|_{L^\infty}\geq \sigma,\quad \forall \ n \in \mathbb{N}. 
\end{equation}
Indeed, if $\|\widetilde u_n\|_{L^\infty} \to 0$, then, by \eqref{2.7} and the definition of $g_2$, there exists $n_0 \in \mathbb N$ such that
$$
g_2(\varepsilon_n x + \varepsilon_n x_n, \widetilde u_n) \leq \frac{\vartheta}{4}\widetilde u_n, \quad \forall \ n \geq n_0.
$$
Recalling that $\|\phi_{\widetilde u_n}\|_{L^\infty} \leq \displaystyle\frac{\vartheta}{4}$ and $F_1'(s)s \geq 0$ for all $s \in \mathbb{R}$, we obtain
\begin{align*}
\int_{\mathbb{R}^3} \big(|\nabla \widetilde u_n|^2 + (V_0+\vartheta) \widetilde u_n^2\big) dx
&\leq \int_{\mathbb{R}^3} \big(|\nabla \widetilde u_n|^2 + (V(\varepsilon_n x + \varepsilon_n x_n) + \vartheta)\widetilde u_n^2\big) dx \\
&= \int_{\mathbb{R}^3} \phi_{\widetilde u_n}\widetilde u_n^2 dx
- \vartheta \int_{\mathbb{R}^3} F_1'(\widetilde u_n)\widetilde u_n dx
+ \int_{\mathbb{R}^3} g_2(\varepsilon_n x + \varepsilon_n x_n, \widetilde u_n)\widetilde u_n dx \\
&\leq \frac{\vartheta}{2}\int_{\mathbb{R}^3} \widetilde u_n^2 dx.
\end{align*}
Since $V_0 > 0$, we deduce that $\widetilde u_n \equiv 0$ for all $n \geq n_0$, which contradicts the fact that $\widetilde u_n \rightharpoonup \widetilde u \not\equiv 0$ in $H^1(\mathbb{R}^3)$. Hence, \eqref{4.1} holds. Together with Lemma \ref{L3.13}, we infer that $\widetilde u_n$ admits a global maximum point $q_n \in B_{R^*}(0)$ for some $R^* > 0$.

Set $y_n := \varepsilon_n(q_n + x_n)$, which is a global maximum point of $w_{\varepsilon_n}$. Moreover, by Lemma \ref{L3.12}, we have
$$
y_n = \varepsilon_n q_n + \varepsilon_n x_n \to x_0 \in \Omega \ \text{ as } n \to \infty.
$$
Therefore, we conclude that
$$
\lim_{n\to\infty} V(y_n) = V(x_0) = V_0.
$$

Next, we establish the Gaussian decay estimate for $w_\varepsilon$. Since $y_\varepsilon$ is a global maximum point of $w_\varepsilon$, we define
$$
v_\varepsilon(z):=w_\varepsilon(y_\varepsilon+\varepsilon z),\quad z\in\mathbb{R}^3,
$$
which attains its global maximum at the origin. Recalling that $w_\varepsilon(x)=u_\varepsilon(x/\varepsilon)$, we have
$$
v_\varepsilon(z)=u_\varepsilon\left(z+\frac{y_\varepsilon}{\varepsilon}\right),\quad z\in\mathbb{R}^3.
$$
We claim that there exist constants $M > 0$ and $R > 1$, independent of $\varepsilon$, such that 
\begin{equation}\label{4.2}
\|v_\varepsilon\|_{L^\infty} \leq M, \quad \sup_{|z|\geq R} v_\varepsilon(z) \leq e^{-2},
\end{equation}
for all $\varepsilon\in(0,\varepsilon^*)$ after decreasing $\varepsilon^*$ if necessary. If the first estimate in \eqref{4.2} does not hold, then there exist a sequence $\varepsilon_n \to 0^+$ such that
$$
\|v_{\varepsilon_n}\|_{L^\infty} > n.
$$
By Lemma \ref{L3.12}, up to a subsequence, there exists a sequence $\{x_n\}\subset \mathbb{R}^3$ such that
$$
\widetilde{u}_n(x) = u_{\varepsilon_n}(x + x_n) \to \widetilde{u} \ \text{ in } H^1(\mathbb{R}^3),
$$
where $\widetilde{u}\not\equiv 0$. The corresponding global maximum point $q_n$ of $\widetilde u_n$ satisfies $q_n \in B_{R^*}(0)$ for some $R^* > 0$ and
$$
y_{\varepsilon_n} = \varepsilon_n(q_n + x_n).
$$
Thus, by the definition of $v_{\varepsilon_n}$, we have
$$
v_{\varepsilon_n}(z) = u_{\varepsilon_n}(z + q_n + x_n) = \widetilde u_n(z + q_n).
$$
It follows from Lemma \ref{L3.13} that
$$
\|v_{\varepsilon_n}\|_{L^\infty}
=\|\widetilde{u}_n\|_{L^\infty}
\leq C,
$$
which is a contradiction.
Similarly, if the second estimate in \eqref{4.2} does not hold, then there exist sequences $\varepsilon_n\to 0^+$ and $\{z_n\}\subset\mathbb{R}^3$ satisfying
$$
|z_n|\geq n
\quad \text{ and } \quad
v_{\varepsilon_n}(z_n) > e^{-2}.
$$
Since $\{q_n\}$ is bounded, we have
$$
|z_n + q_n| \geq |z_n| - |q_n| \to +\infty \ \text{ as } n \to \infty.
$$
Consequently, by Lemma \ref{L3.13}, we obtain
$$
v_{\varepsilon_n}(z_n) = \widetilde{u}_n(z_n + q_n) \to 0,
$$
which is a contradiction. Thus, \eqref{4.2} holds.
By the uniform estimate for the Poisson term established in the proof of Lemma \ref{L3.12}, after decreasing $\varepsilon^*$ if necessary, we have
$$
0 \leq \phi_{v_\varepsilon}(z) = \phi_{u_\varepsilon}\left(z + \frac{y_\varepsilon}{\varepsilon}\right) \leq \frac{\vartheta}{4}, \quad z\in\mathbb{R}^3.
$$
Since $u_\varepsilon$ is a positive solution of problem \eqref{2.3}, $v_\varepsilon$ satisfies
$$
-\Delta v_\varepsilon + V(y_\varepsilon + \varepsilon z)v_\varepsilon - \phi_{v_\varepsilon}v_\varepsilon
= \vartheta v_\varepsilon \log v_\varepsilon^2 + v_\varepsilon^5
\quad \text{in } \mathbb{R}^3.
$$
Recalling that $V(x)\geq 0$ and, by \eqref{4.2}, we obtain
$$
0 < v_\varepsilon(z) \leq e^{-2} < 1, \quad |z|\geq R
$$
and
$$
-\Delta v_\varepsilon
=\left(\phi_{v_\varepsilon} - V(y_\varepsilon + \varepsilon z) + v_\varepsilon^4\right)v_\varepsilon
+ \vartheta v_\varepsilon \log v_\varepsilon^2 \leq \left(\frac{\vartheta}{4}+1\right)v_\varepsilon + \vartheta v_\varepsilon \log v_\varepsilon^2 \quad \text{ in } \mathbb{R}^3\setminus \overline{B_R(0)}.
$$
Thus, we have
\begin{equation}\label{4.3}
\begin{cases}
-\Delta v_\varepsilon \leq \vartheta v_\varepsilon \log v_\varepsilon^2 + \left(\dfrac{\vartheta}{4}+1\right)v_\varepsilon,
& \text{ in } \mathbb{R}^3\setminus \overline{B_R(0)},\\[4pt]
v_\varepsilon \leq e^{-2},
& \text{ on } \partial B_R(0).
\end{cases}
\end{equation}
Following the argument in \cite[Proposition 3.3]{ZZ2020}, we define
$$
W(z) = e^{-2}\exp\left(-\frac{\vartheta}{2}\big(|z|-R\big)^2\right),\quad |z|\geq R.
$$
Since $W$ is radially symmetric, a direct computation gives
$$
\frac{\partial W}{\partial |z|} = -\vartheta\big(|z|-R\big)W
\quad
\text{and}
\quad
\frac{\partial^2 W}{\partial |z|^2} = \left(\vartheta^2\big(|z|-R\big)^2 - \vartheta\right)W.
$$
For $|z|>R$, we have
$$
\Delta W
=\frac{\partial^2 W}{\partial |z|^2}+\frac{2}{|z|}\frac{\partial W}{\partial |z|}
=\left(\vartheta^2(|z|-R)^2-\vartheta-\frac{2\vartheta(|z|-R)}{|z|}\right)W.
$$
It follows from the definition of $W$ that
$$
\log W^2 = -4 - \vartheta(|z|-R)^2.
$$
Hence, we obtain
\begin{align*}
&-\Delta W -\vartheta W\log W^2 -\left(\frac{\vartheta}{4}+1\right)W \\
&=\left(-\vartheta^2(|z|-R)^2+\vartheta+\frac{2\vartheta(|z|-R)}{|z|}\right)W
+\left(4\vartheta+\vartheta^2(|z|-R)^2\right)W
-\left(\frac{\vartheta}{4}+1\right)W \\
&=\left(\frac{19\vartheta}{4}-1+\frac{2\vartheta(|z|-R)}{|z|}\right)W
>0.
\end{align*}
Moreover, $W(z)=e^{-2}$ for all $z\in\partial B_R(0)$.
Hence, $W$ satisfies
\begin{equation}\label{4.4}
\begin{cases}
-\Delta W \geq \vartheta W\log W^2 + \left(\dfrac{\vartheta}{4}+1\right)W,
& \text{in } \mathbb{R}^3\setminus \overline{B_R(0)},\\[4pt]
W = e^{-2},
& \text{on } \partial B_R(0).
\end{cases}
\end{equation}
We next claim that
\begin{equation}\label{4.5}
v_\varepsilon(z)\leq W(z), \quad |z|\geq R.
\end{equation}
For any $\tau>0$, since $v_\varepsilon \le W$ on $\partial B_R(0)$, by continuity, we have $(v_\varepsilon - W - \tau)^+ = 0$ near $\partial B_R(0)$. On the other hand, since $W>0$ and $v_\varepsilon(z)\to 0$ as $|z|\to\infty$ for fixed $\varepsilon$, we have $(v_\varepsilon - W - \tau)^+ = 0$ for $|z|$ sufficiently large. Thus, $(v_\varepsilon - W - \tau)^+$ has compact support in $\mathbb R^3\setminus \overline{B_R(0)}$ and belongs to $H_0^1(\mathbb R^3\setminus \overline{B_R(0)})$. Subtracting \eqref{4.4} from \eqref{4.3} and taking $(v_\varepsilon - W - \tau)^+$ as a testing function, we obtain
\begin{align*}
&\int_{\mathbb{R}^3\setminus \overline{B_R(0)}} \nabla(v_\varepsilon - W)\cdot \nabla (v_\varepsilon - W - \tau)^+dz\\
&=\int_{\mathbb{R}^3 \setminus \overline{B_R(0)}} \big|\nabla (v_\varepsilon - W - \tau)^+\big|^2 dz \\
&\leq \int_{\mathbb{R}^3\setminus \overline{B_R(0)}}
\left(\vartheta v_\varepsilon \log v_\varepsilon^2 - \vartheta W \log W^2
+\left(\frac{\vartheta}{4}+1\right)(v_\varepsilon-W)\right)
(v_\varepsilon - W - \tau)^+ dz.
\end{align*}
Since $\vartheta\geq1$, 
the function
$\displaystyle s\mapsto \vartheta s\log s^2 + \left(\frac{\vartheta}{4}+1\right)s$
is strictly decreasing on $(0,e^{-2}]$,
together with the fact that $0 < W(z) < v_\varepsilon(z) \leq e^{-2}$ whenever $(v_\varepsilon - W - \tau)^+ > 0$, we have
$$
\int_{\mathbb{R}^3\setminus \overline{B_R(0)}}
\left(\vartheta v_\varepsilon \log v_\varepsilon^2 - \vartheta W \log W^2
+\left(\frac{\vartheta}{4}+1\right)(v_\varepsilon-W)\right)
(v_\varepsilon - W - \tau)^+ dz \leq 0.
$$
Hence, $(v_\varepsilon - W - \tau)^+ \equiv 0$. Letting $\tau \to 0^+$, we deduce that
$$
v_\varepsilon(z) \leq W(z) = e^{-2}\exp\left(-\frac{\vartheta}{2}(|z|-R)^2\right), \quad |z|\geq R.
$$
Since
$\displaystyle(|z|-R)^2 \geq \frac{1}{2}|z|^2 - R^2$,
combining the above estimate with \eqref{4.2}, we conclude that
$$
0 < v_\varepsilon(z) \leq C_1 \exp\left(-\frac{\vartheta}{4}|z|^2\right), \quad z\in\mathbb{R}^3,
$$
where
$C_1 = \displaystyle\max\{M,e^{-2}\}\exp\left(\frac{\vartheta R^2}{2}\right)$
is independent of $\varepsilon$.
Recalling that $v_\varepsilon(z)=w_\varepsilon(y_\varepsilon+\varepsilon z)$, we obtain
$$
0 < w_\varepsilon(x) \leq C_1 \exp\left(-C_2\frac{|x-y_\varepsilon|^2}{\varepsilon^2}\right), \quad x\in\mathbb{R}^3,
$$
for all $\varepsilon\in(0,\varepsilon^*)$, where $C_2=\displaystyle\frac{\vartheta}{4}$ and $C_1,C_2>0$ are independent of $\varepsilon$. Relabelling $(w_\varepsilon,\phi_\varepsilon)$ as $(u_\varepsilon,\phi_\varepsilon)$, we complete the proof.

\subsection*{Acknowledgements.}
The authors warmly thank the anonymous referee for her/his useful and nice comments on the paper.\\

\noindent
\textbf{Ethics Approval.}
There are no experiments or data related to ethical research in this article.\\

\noindent
\textbf{Funding.}
This work was supported by the Scientific Research Project for the Youth Scholars of Higher Education of Anhui Province under Grant No. 2025AHGXZK40611.\\

\noindent
\textbf{Conflict of Interest Statement.}  The authors declare that they have no conflict of interest.\\

\noindent
\textbf{Data Availability Statement.}  Data sharing is not applicable to this article as no new data were created or analyzed in this study.

\end{document}